\documentclass[11pt,a4paper]{article}
\usepackage[T1]{fontenc}
\usepackage{lmodern}
\usepackage[margin=25mm,footskip=12mm]{geometry}
\usepackage{amsmath,amssymb,amsthm}
\usepackage{booktabs,array,longtable,enumitem}
\usepackage[numbers,sort&compress]{natbib}
\usepackage{microtype}
\usepackage{xcolor,xurl}
\usepackage[font=small,labelfont=bf,labelsep=period]{caption}
\definecolor{ink}{HTML}{183752}
\usepackage[colorlinks=true,allcolors=ink,bookmarksnumbered=true]{hyperref}
\hypersetup{
  pdftitle={The Ramsey number R(C4,C6,C8) = 12},
  pdfauthor={Zehui Shao, Hanxin Jiang, Xiaodong Xu and Shaohui Wang},
  pdfsubject={Three-colour Ramsey numbers for even cycles},
  pdfkeywords={Ramsey numbers, cycles, extremal graphs, external paths, computer-assisted proof}}
\setlist[enumerate,1]{label=(\arabic*),leftmargin=*,topsep=4pt,itemsep=2pt,parsep=0pt}
\allowdisplaybreaks[1]
\theoremstyle{plain}
\newtheorem{theorem}{Theorem}
\newtheorem{lemma}[theorem]{Lemma}
\newtheorem{corollary}[theorem]{Corollary}

\newcommand{\ex}{\operatorname{ex}}
\newcommand{\R}{G_R}
\newcommand{\G}{G_G}

\newcommand{\arr}{\longrightarrow}
\newtheorem{slemma}{Lemma}

\newtheorem{sproposition}{Proposition}

\newcommand{\id}[1]{\texttt{#1}}
\newcounter{proofline}
\newcommand{\pline}[2]{\par\stepcounter{proofline}%
  \hangindent=\dimexpr 2.4em+#1em\relax\hangafter=1%
  \makebox[1.6em][r]{\scriptsize\arabic{proofline}}\hspace{.8em}\hspace{#1em}#2\strut}
\newcounter{suppalg}
\renewcommand{\thesuppalg}{S\arabic{suppalg}}
\newenvironment{rblock}[2]{%
  \par\medskip\noindent\begin{minipage}{\linewidth}
  \small\normalfont\setlength{\parindent}{0pt}\setlength{\parskip}{0pt}
  \setlength{\baselineskip}{13pt}
  \refstepcounter{suppalg}\label{#1}\setcounter{proofline}{0}%
  \hrule height .7pt\vspace{3pt}%
  \textbf{Algorithm \thesuppalg.}\enspace #2\par\vspace{3pt}\hrule height .35pt\vspace{3pt}%
}{\par\vspace{3pt}\hrule height .55pt\end{minipage}\par\medskip}

\title{\LARGE\bfseries The Ramsey number \boldmath$R(C_4,C_6,C_8)=12$}
\author{Zehui Shao$^{\mathrm{a}}$\quad Hanxin Jiang$^{\mathrm{a},*}$\quad
  Xiaodong Xu$^{\mathrm{b}}$\quad Shaohui Wang$^{\mathrm{c}}$}
\date{}
\makeatletter
\renewcommand{\@maketitle}{%
  \begin{center}
    {\@title\par}
    \vspace{12pt}
    {\large\@author\par}
    \vspace{8pt}
    {\small
      $^{\mathrm{a}}$Institute of Computing Science and Technology, Guangzhou University,\\
      Guangzhou 510006, China\\[3pt]
      $^{\mathrm{b}}$Guangxi Academy of Sciences, Nanning, Guangxi 530007, China\\[3pt]
      $^{\mathrm{c}}$Department of Mathematics, Louisiana Christian University,\\
      Pineville, LA 71359, USA\par
      \vspace{6pt}
      $^{*}$Corresponding author: Hanxin Jiang
      (\href{mailto:hxjiang@e.gzhu.edu.cn}{\texttt{hxjiang@e.gzhu.edu.cn}})\par}
  \end{center}\par}
\makeatother

\begin{document}
\pdfbookmark[0]{The Ramsey number R(C4,C6,C8) = 12}{paper}
\maketitle

\begin{abstract}
We prove $R(C_4,C_6,C_8)=12$. The upper bound combines local
arrow relations with structural bounds for graphs avoiding short
even cycles. We give sharp attachment bounds in terms of the number
of active core vertices and a lower bound on exterior degrees, and
prove $\ex(q,\{C_6,K_4,W_5\})=2q-3$ for $2\le q\le11$.
A twelve-vertex $C_8$-free graph with at least twenty-three edges
has either a four-set with at most three external neighbours or a
seven-set spanning at most one edge. A maximal-colour argument
then yields the Ramsey upper bound. Nine independently checked
certificates of unsatisfiability establish three groups of finite
graph claims. The supplementary material gives the detailed proofs
of two local arrow relations and the encodings for the nine checks.
An explicit colouring of $K_{11}$ establishes the lower bound.

\end{abstract}

\section{Introduction}
For graphs $H_1,H_2,H_3$, the Ramsey number $R(H_1,H_2,H_3)$
is the least $N$ such that every three-colouring of $E(K_N)$
contains a copy of $H_i$ in colour $i$ for some $i$.
Write $R_k(H)$ for the diagonal $k$-colour number.
Cycle Ramsey numbers depend strongly on parity and on the relative
lengths of the targets. For fixed $p,q\ge2$ and sufficiently large
$m$, Erd\H{o}s, Faudree, Rousseau and Schelp~\cite{EFRS} proved
$R(C_m,C_{2p},C_{2q})=m+p+q-2$.
For odd $n$, \L uczak~\cite{Luczak} proved the upper bound
$R_3(C_n)\le(4+o(1))n$. Together with the standard lower bound
$R_3(C_n)\ge4n-3$ for odd $n$, this yields
$R_3(C_n)=(4+o(1))n$ as $n\to\infty$ through odd integers.
Kohayakawa, Simonovits and Skokan~\cite{KSS} announced the exact
result $R_3(C_n)=4n-3$ for sufficiently large odd $n$ and
outlined its proof. Jenssen and Skokan~\cite{JenssenSkokan} subsequently
proved $R_k(C_n)=2^{k-1}(n-1)+1$ for fixed $k\ge2$ and
sufficiently large odd $n$.

For fixed positive $\alpha_1,\alpha_2,\alpha_3$, Figaj and
\L uczak~\cite{FigajLuczakEven} proved
\[
 R(C_{2\lfloor\alpha_1n\rfloor},C_{2\lfloor\alpha_2n\rfloor},
 C_{2\lfloor\alpha_3n\rfloor})
 =\bigl(\alpha_1+\alpha_2+\alpha_3+
 \max_i\alpha_i+o(1)\bigr)n.
\]
Benevides and Skokan~\cite{BenevidesSkokan} obtained the exact
formula $R_3(C_n)=2n$ for sufficiently large even $n$.
For short cycles the known diagonal values include
$R_3(C_4)=11$~\cite{Radziszowski},
$R_3(C_6)=12$~\cite{Radziszowski,YangRowlinson} and
$R_3(C_8)=16$~\cite{Radziszowski,SunYang}.
The diagonal values do not settle the case of three distinct even cycles.
We consider the three shortest such cycles.

Exact small Ramsey numbers are often difficult to determine.
In the classical two-colour clique setting, McKay and Zhang used
substantial computation to prove $R(3,8)=28$, and McKay and
Radziszowski used a long computation to prove $R(4,5)=25$
\cite{McKayZhang1992,McKayRadziszowski1995}.
For cycles, Sun, Yang, Lin and Zheng established $R_4(C_4)=18$;
the upper bound also required large-scale computation
\cite{SunYangLinZheng2007,Radziszowski}.
Revision 18 of the survey lists bounds for several related cases,
including $18\le R_4(C_6)\le20$ and $27\le R_5(C_4)\le29$,
and reports no exact value for either~\cite{Radziszowski}.
The number of possible edge-colourings grows rapidly, making
direct searches costly, while hand arguments can require many
cases. This motivates structural reductions that leave only a
small number of finite checks.

\begin{theorem}\label{thm:ramsey-final41}
$R(C_4,C_6,C_8)=12$.
\end{theorem}

The proof has two single-graph components. First, excluding a
range of short external paths limits how densely a core can attach
to its exterior. Theorem~\ref{thm:active-budget52} refines the
usual shortest-path edge count by the number of active core vertices
and a lower bound on exterior degrees. These sharp bounds apply
without a colouring and are used for several different cores.
They lead to a small-order extremal theorem for
$\{C_6,K_4,W_5\}$, including a sharp ten-vertex bound at
minimum degree three. Second, Theorem~\ref{thm:blue-witness53}
forces one of two small configurations in a dense octagon-free graph.
Arrow relations turn these configurations into the required colours.
The final argument chooses a maximal hexagon-free colour class,
excludes its dense cores, and compares its edge count with the
extremal theorem.

The nine finite checks concern two arrow relations, a ten-vertex
degree bound and four cases for graphs without an eight-cycle.
Section~\ref{sec:certificates53} summarises their role.
Section~\ref{sec:hand-arrows} gives full proofs of two other
arrow relations, and Proposition~\ref{prop:diamonds52} gives an
extremal construction. Sections~\ref{sec:cases}--\ref{sec:runs}
describe the encodings, certificates and verification procedure.
We also use the tabulated extremal values
$\ex(11,C_4)=18$ and $\ex(12,C_4)=21$~\cite{McKay}.

All graphs are finite and simple; subgraphs need not be induced.
The notation $F\arr(H_1,H_2)$ means that every two-colouring of
$E(F)$ contains $H_1$ in the first colour or $H_2$ in the second.
Path lengths count edges. We write $e(F)$ for the number of edges,
$\delta(F)$ for minimum degree, $F[X]$ for an induced subgraph,
$\lambda(F)$ for the largest component order, and $I_s$ for an
independent graph of order $s$.
The join $F\vee H$ adds all edges between two disjoint graphs.
The extremal number $\ex(n,\mathcal F)$ is the largest number of
edges in an $n$-vertex graph containing no member of $\mathcal F$.
A colouring avoiding red $C_4$, green $C_6$ and blue $C_8$ is
called avoiding.
\subsection{An explicit eleven-vertex colouring}

\begin{theorem}\label{thm:lower}
There is an avoiding three-colouring of $K_{11}$. Consequently,
$R(C_4,C_6,C_8)\geq12$.
\end{theorem}
\begin{proof}
Use vertex set $\{1,2,\ldots,11\}$. A pair $(i,j)$ denotes an unordered
edge. Give the red and green graphs the following edge sets:
\begin{align*}
 E(\R)=\{& (1,11),(2,9),(3,8),(3,10),(4,9),(4,10),\\
          & (5,8),(6,8),(7,8),(7,9),(7,11),(8,10)\},\\[2pt]
 E(\G)=\{& (1,10),(2,8),(2,11),(3,9),(4,8),(4,11),\\
          & (5,9),(5,10),(5,11),(6,9),(6,10),(6,11),\\
          & (7,10),(8,11),(9,10),(9,11),(10,11)\}.
\end{align*}
The blue graph consists of a clique on $\{1,\ldots,7\}$, the triangle
on $\{1,8,9\}$, and the two edges $(2,10)$ and $(3,11)$.
These three edge sets are disjoint and have sizes $12,17,26$;
inspection of the displayed sets shows that their union is $E(K_{11})$.

The unique cyclic block of the red graph is a theta graph with endpoints
$8$ and $10$ and the three internally disjoint paths
\[
 (8,10),\qquad (8,3,10),\qquad (8,7,9,4,10).
\]
Their lengths are $1,2,4$. The red cycles have lengths $3,5,6$;
all remaining red edges lie in trees attached to this block.
There is no red $C_4$.

The green cyclic blocks are $K_4-(2,4)$ on $\{2,4,8,11\}$ and
$K_5-(5,6)$ on $\{5,6,9,10,11\}$. They share only vertex $11$;
the other green edges are pendant edges. Every green cycle lies in
a block of order at most five, so there is no green $C_6$.

The blue blocks have orders $7,3,2,2$ and meet only at cutvertices.
Every blue cycle lies in a block of order at most seven.
The blue graph contains no $C_8$, completing the proof.
\end{proof}
\section{The local arrow relations}
Let the parts of $K_{a,b,c}$ be
$X=\{x_1,\ldots,x_a\}$, $Y=\{y_1,\ldots,y_b\}$, and
$Z=\{z_1,\ldots,z_c\}$. Define
\begin{equation}\label{eq:two-new}
 T_1=K_{4,3,3}-\{x_2y_2,y_3z_1\},\qquad
 T_2=K_{4,4,2}-x_1y_4.
\end{equation}
Both graphs have ten vertices and 31 edges.

\begin{table}[htbp]
\centering
\caption{Local arrow relations used below. The two
tripartite relations retain a computational proof.}\label{tab:arrows44}
\begin{tabular}{@{}lll@{}}
\toprule
Graph & Arrow relation & Proof or source\\
\midrule
$K_{4,5}$ & $(C_4,C_6)$ & Lemma~\ref{lem:k45} (direct proof)\\
$K_7-e$ & $(C_4,C_6)$ & Lemma~\ref{lem:k7-minus} (direct proof)\\
$K_{5,5}$ & $(C_4,C_8)$ & Lemma~\ref{lem:known-bip}, \cite{ZhangSun}\\
$T_1$ & $(C_4,C_8)$ & Lemma~\ref{lem:three-inputs} (computation)\\
$T_2$ & $(C_4,C_8)$ & Lemma~\ref{lem:three-inputs} (computation)\\
\bottomrule
\end{tabular}
\end{table}
The relations for $K_{4,3,3},K_{4,4,2},K_{4,4,3},K_{4,4,4}$
follow from those for $T_1,T_2$ by taking subgraphs.

\subsection{Elementary arrow graphs}

\begin{lemma}\label{lem:k45}
$K_{4,5}\arr(C_4,C_6)$.
\end{lemma}
\begin{proof}
Write the red neighbourhoods of the five vertices in one part as
$S_1,\ldots,S_5\subseteq[4]$ and extend red until it is maximal
$C_4$-free. No pair of elements of $[4]$ can occur in two sets.
Classifying by $\max_j|S_j|$ gives five maximal systems with
maximum four, five with maximum three, and two with maximum
two. In each of these twelve systems the complementary edges
contain a blue $C_6$. Lemma~\ref{supp:k45} gives the classification,
and Table~\ref{tab:k45-cases} lists a cycle for each system.
\end{proof}

\begin{lemma}\label{lem:known-bip}
$K_{5,5}\arr(C_4,C_8)$.
\end{lemma}
\begin{proof}
This is the case $m=4$ of
$b(C_{2m};K_{2,2})=m+1$ in \cite{ZhangSun}.
Here $b$ denotes the balanced bipartite Ramsey number.
\end{proof}
\subsection{The arrow relation for \texorpdfstring{$K_7-e$}{K7 minus one edge}}

\begin{lemma}\label{lem:k7-minus}
$K_7-e\arr(C_4,C_6)$.
\end{lemma}
\begin{proof}
Suppose an avoiding red--green colouring exists, and let $16$
be the missing edge. Adding it in green and using
$R(C_4,C_6)=7$~\cite{Radziszowski} gives a green six-cycle
through $16$. Label its remaining path $123456$, with vertex
$7$ outside. Adding $16$ in red instead gives a red path
$1rs6$ of length three. Since $12,23,34,45,56$ are green,
reversing the green path leaves five possibilities for $(r,s)$:
$(3,7),(4,2),(4,7),(5,2),(5,7)$. The remaining edge choices
split into twelve short forcing branches. Each ends in a red
$C_4$ or green $C_6$. Lemma~\ref{supp:k7-minus} and
Table~\ref{tab:k7-hand} give all the forced edges and supporting cycles.
\end{proof}

\begin{lemma}\label{lem:three-inputs}
$T_1\arr(C_4,C_8)$ and $T_2\arr(C_4,C_8)$.
\end{lemma}
\begin{proof}
Section~\ref{sec:twoarrows} gives the two edge-colouring formulas.
The reproduction archive contains their inputs and checked
empty-clause certificates (Table~\ref{tab:cases}).
They exclude every colouring with no red $C_4$ and no blue $C_8$.
\end{proof}
\section{Edge bounds without short external paths}
\begin{theorem}\label{thm:external-general52}\label{lem:attachment36}
Let $F$ be a connected graph and let $Q\subsetneq V(F)$ have at least
two vertices. Suppose that some path of length at least two has
distinct endpoints in $Q$ and all internal vertices outside $Q$.
Such a path is called an external $Q$-path. Put $X=V(F)\setminus Q$,
$w=|X|$, and $m_X=e(F[X])+e_F(Q,X)$.
If, for an integer $\ell\geq2$, no such path has length
$2,\ldots,\ell$, then
\[
 w\geq\ell,\qquad
 m_X\leq\binom{w-\ell+3}{2}+\ell-2.
\]
The bound is sharp for every $w\geq\ell$, even when $F$ is
$2$-connected and $F[Q]=K_2$.
\end{theorem}
\begin{proof}
Every vertex of $X$ has at most one neighbour in $Q$.
Choose an endpoint $q\in Q$ of an external $Q$-path.
Construct a graph $H$ on $X\cup\{a,b\}$ by retaining $F[X]$,
replacing the edges from $q$ to $X$ by edges from $a$, and
replacing all other edges from $Q$ to $X$ by edges from $b$.
No parallel edges arise, and $e(H)=m_X$.
Every component of $F[X]$ meets $Q$, and one meets both $q$
and $Q\setminus\{q\}$. It follows that $H$ is connected.
An $a,b$-path in $H$ lifts to an external $Q$-path in $F$,
so $s=d_H(a,b)\geq\ell+1$. In particular $w\geq\ell$.

Let $P$ be a shortest $a,b$-path and put $r=w+1-s$.
The path has no chords, and any vertex outside $P$ has at
most three neighbours on $P$: neighbours at indices differing
by at least three would shorten $P$. Therefore
\[
 m_X\leq s+3r+\binom r2
      =\binom{w-s+4}{2}+s-3
      \leq\binom{w-\ell+3}{2}+\ell-2.
\]
The last expression before the inequality is decreasing in $s$.

For equality take $Q=\{a,b\}$ with the edge $ab$ and an external
$a,b$-path with $\ell$ internal vertices. Replace its first
internal vertex by a clique of order $w-\ell+1$, joined to $a$
and to the next path vertex. This graph is $2$-connected, its
shortest external $a,b$-path has length $\ell+1$, and its attached
edge count is the stated bound.
\end{proof}

The counting argument is the standard shortest-path proof of Ore's
edge bound for prescribed order and diameter~\cite{Ore}. Here it is applied
after replacing the core by two terminals. In a $2$-connected
graph every nonempty component outside a proper core has two
distinct core neighbours, so the existence hypothesis on an
external path is automatic.

\begin{corollary}\label{cor:cycle-core-general52}
Let $F$ be a $2$-connected $C_k$-free graph, and let
$Q\subsetneq V(F)$ have at least two vertices. Suppose
$2\leq\ell\leq k-1$ and every two distinct vertices of $Q$
are joined in $F[Q]$ by a path of each length
$k-\ell,\ldots,k-2$. Then, with $w=|V(F)\setminus Q|$,
\[
 w\geq\ell,\qquad
 e(F)-e(F[Q])\leq\binom{w-\ell+3}{2}+\ell-2.
\]
\end{corollary}
\begin{proof}
An external $Q$-path of length $r\in\{2,\ldots,\ell\}$,
together with a core path of length $k-r$ between its endpoints,
would form a $C_k$. Apply Theorem~\ref{thm:external-general52}.
\end{proof}

In particular, the cases used below are
\begin{align}
 \ell=4:&\quad w\ge4,\quad m_X\le\binom{w-1}{2}+2,
       \label{eq:attachment36}\\
 \ell=5:&\quad w\ge5,\quad m_X\le\binom{w-2}{2}+3.
       \label{eq:attachment-five37}
\end{align}

Let $F$ be a finite simple 2-connected graph, let
$Q\subsetneq V(F)$ with $|Q|\ge2$, and put $X=V(F)\setminus Q$,
$w=|X|$ and $m_X=e(F[X])+e_F(Q,X)$.
A $Q$-path is a path with distinct endpoints in $Q$ and all
internal vertices in $X$. A vertex of $Q$ is active if it has
a neighbour in $X$; let $t$ denote the number of active vertices.

\begin{theorem}\label{thm:active-budget52}
Suppose that $F$ has no $Q$-path of lengths $2,3,4$.
Then $t\ge2$, $w\ge2t$, and
\[
 m_X\le \binom{w-t+1}{2}+t.
\]
If every vertex of $X$ has degree at least $d\ge2$ in $F$, then
$w\ge td$. The displayed upper bound is sharp for each
$t\ge2$, $d\ge2$ and $w\ge td$.

If, in addition, $Q$-paths of length five are forbidden and
every vertex of $X$ has degree at least $d\ge2$, then
$w\ge td+1$ and, with $z_*=w-td$,
\begin{equation}\label{eq:active-five52}
 m_X\le t\left(\binom{d}{2}+1\right)
           +t(d-1)z_*+\binom{z_*}{2}.
\end{equation}
This bound is sharp for every $t\ge2$, $d\ge2$, and $w\ge td+1$.
\end{theorem}

\begin{proof}
Every vertex in $X$ has at most one neighbour in $Q$.
For the active vertices $q_1,\ldots,q_t$, put
$A_i=N_F(q_i)\cap X$, $B_i=N_{F[X]}(A_i)\setminus A_i$,
and $U_i=A_i\cup B_i$.
The absence of $Q$-paths of lengths at most four implies that
the $U_i$ are disjoint and $A_i$ has no neighbours in
$X\setminus U_i$. In detail, an edge between two different
$A_i$ gives a length-three path, and a vertex in two different
$B_i$ gives a length-four path. Two-connectivity implies $t\ge2$
and $B_i\ne\varnothing$: otherwise $q_i$ separates $A_i$
from $Q\setminus\{q_i\}$.
Consequently $u_i=|U_i|\ge2$ and $w\ge2t$.
If degrees on $X$ are at least $d$, a vertex in $A_i$ has
degree at most $u_i$, giving $u_i\ge d$ and $w\ge td$.

Write $a_i=|A_i|$, $b_i=|B_i|$ and $k=\sum a_i$.
Ignoring missing edges outside the $A_i$ gives
\[
 m_X\le k+\binom{w-k}{2}
            +\sum_{i=1}^t\left(\binom{a_i}{2}+a_i b_i\right).
\]
For an upper bound, enlarge the $b_i$ until their sum is $w-k$.
For fixed $a_i$, allocate all excess over $b_i=1$ to a largest
$a_i$. Moving a unit from another $a_j>1$ to this largest
$a_i$ cannot decrease the resulting expression: it increases
the convex quadratic sum and does not decrease the largest
coefficient of the remaining excess $\sum_i(b_i-1)$. It suffices
to take
\[
 (a_1,a_2,\ldots,a_t)=(k-t+1,1,\ldots,1),\qquad
 (b_1,b_2,\ldots,b_t)=(w-k-t+1,1,\ldots,1).
\]
Substitution yields
\[
 m_X\le \binom{w-t+1}{2}+t-(t-2)(k-t)
       \le \binom{w-t+1}{2}+t.
\]
This optimisation drops the additional conditions $u_i\ge d$.

Now exclude length five as well. There are no edges between
different $U_i$: such an edge, with paths of length at most
two from its endpoints to $q_i,q_j$, would give a forbidden
$Q$-path. Put $Z=X\setminus\bigcup U_i$ and $z=|Z|$.
One has $z\ge1$, since otherwise each $U_i$ is attached to
the rest only at $q_i$, a cutvertex. Vertices in $Z$ meet
only the $B_i$ among the groups. Therefore
\[
 m_X\le \sum_i\binom{u_i}{2}+(1-z)k
              +z(w-z)+\binom{z}{2}.
\]
Since $z\ge1$ and $k\ge t$, replace $k$ by $t$ for an
upper bound. For fixed sum $\sum u_i=w-z$ and $u_i\ge d$,
convexity makes the quadratic sum largest when all but one
of the $u_i$ equal $d$. Put $U=w-d(t-1)$. It follows that
\[
 m_X\le \binom{U}{2}+(t-1)\binom{d}{2}+t
                  +\bigl(d(t-1)-t\bigr)z.
\]
The coefficient of $z$ is nonnegative for $d,t\ge2$.
As $1\le z\le w-td$, its maximum occurs at $z=z_*$.
Substituting gives \eqref{eq:active-five52}.

For sharpness in the first assertion, take a complete core
with active vertices $q_1,\ldots,q_t$. Outside it, take
singletons $a_i$ and pairwise disjoint nonempty sets $B_i$
whose union induces a clique, with $|B_i|\ge d-1$ and
$\sum |B_i|=w-t$. Join $a_i$ to $q_i$ and to every vertex
of $B_i$, and add no other edges at the $a_i$ or between
the core and its exterior. Every exterior vertex has degree
at least $d$, the graph is 2-connected, and the shortest
$Q$-path has length five. Its attached edge count is
$\binom{w-t}{2}+(w-t)+t=\binom{w-t+1}{2}+t$.

For the second assertion, take $t$ disjoint complete groups
$U_i$ of order $d$, designate one vertex $a_i$ in each, and
take a clique $Z$ of order $z_*$. Join $q_i$ only to $a_i$
outside the core, and join $Z$ to every vertex in
$U_i\setminus\{a_i\}$ for each $i$. Do not join different
$U_i$. Every exterior degree is at least $d$, the graph is
2-connected, and the shortest $Q$-path has length six.
Its attached edge count is exactly \eqref{eq:active-five52}.
\end{proof}

\begin{corollary}\label{cor:small-active52}
Let $F$ be 2-connected and $Q$ a proper vertex set of order at least two.
The following consequences hold.
\begin{enumerate}
\item If a five-vertex core has at most nine edges, seven
outside vertices, and no $Q$-path of lengths two through
four, then $e(F)\ge23$ forces exactly two active core vertices.
\item If $F$ is $C_6$-free, $Q=K_4$, $|X|=8$, every vertex
in $X$ has degree at least three, and no $Q$-path of lengths
two through five exists, then $e(F)\le22$.
\end{enumerate}
\end{corollary}
\begin{proof}
For (1), $w\ge2t$ allows only $t=2,3$; when $t=3$, the
first bound is $m_X\le\binom{5}{2}+3=13$.
For (2), $w\ge3t+1$ forces $t=2$. With $d=3$, $z_*=2$,
\eqref{eq:active-five52} gives $m_X\le17$. If equality held,
both inequalities involving $z$ and $k$ in the proof would
be equalities: $d(t-1)-t=1>0$ forces $z=2$, and $1-z<0$
forces $k=2$. Both $U_i$ are complete triples with a
unique attachment vertex, $Z$ is an edge, and all edges
from $Z$ to the two nonattachment vertices of either triple
are present. Naming these pairs $b_1,b_2$ and $c_1,c_2$,
and $Z=\{z_1,z_2\}$, yields the six-cycle
$b_1b_2z_1c_1c_2z_2b_1$. This is impossible.
It follows that $m_X\le16$ and $e(F)\le6+16=22$.
\end{proof}
\section{Small graphs with no six-cycle}
\label{sec:hexagon-tools53}

Put $\mathcal H=\{C_6,K_4,W_5\}$, where $W_5=K_1\vee C_4$.
The attachment bounds below are the $\ell=4,5$ cases of
Theorem~\ref{lem:attachment36}; their parameter refinements
are those of Theorem~\ref{thm:active-budget52}.
We use Dirac's bound $c(F)\ge\min\{|V(F)|,2\delta(F)\}$
for 2-connected graphs~\cite{Dirac}, and the fact that a
nonbipartite graph of order $q$ with $\delta(F)\ge(q+2)/3$
has cycles of every length from its shortest cycle to its longest
cycle, and its shortest cycle has length three or four
\cite[Theorem 1.7]{BrandtFaudreeGoddard}.
We also record the following published cycle--star result.
\begin{theorem}\label{thm:c6-star}
For $n=7,8$, $R(C_6,K_{1,n})=n+4$.
\end{theorem}
This is Theorem~5 of \cite{ZhangBroersmaChen}. Consequently,
every $C_6$-free graph on eleven or twelve vertices has a
vertex of degree at most three.

\subsection{Sharp bounds for small blocks}

\begin{lemma}\label{lem:small-block34}
Every 2-connected $C_6$-free graph of order $6\le q\le9$
has a vertex of degree at most two.
\end{lemma}
\begin{proof}
Suppose $\delta(F)\ge3$. A longest cycle has length
$c\in\{7,8,9\}$ by Dirac's bound and the exclusion of
$C_6$. Label it $0,1,\ldots,c-1,0$ cyclically.

For $c=7$, distance-two chords close a $C_6$. The remaining
chords are $t_i=\{i,i+3\}$. Chords $t_i,t_{i+2}$ conflict:
at $i=0$ they give $0,3,4,5,2,1,0$. At most three
chords occur, insufficient for minimum degree three when
$q=7$. An outside vertex has no consecutive cycle neighbours,
which extend the cycle, or neighbours at cyclic distance
three, which close a $C_6$. Its neighbours therefore have
pairwise distance two, allowing at most two. This excludes
$q=8$. At $q=9$, the two outside vertices $x,y$ must be
adjacent and each has two cycle neighbours. Choose distinct
$u\in N_C(x)$, $v\in N_C(y)$. Their cyclic distance is
one, two or three; the path $u,x,y,v$ closes respectively
a $C_9,C_8,C_6$, all forbidden.

For $c=8$, the possible chords are $s_i=\{i,i+2\}$ and
the four diameters $t_i=\{i,i+4\}$. Two short chords
with nonconsecutive indices shorten two disjoint two-edge
arcs and give $C_6$. There are at most two, necessarily
consecutive. Also $t_i,t_{i+2}$ conflict, as shown by
$0,1,2,6,5,4,0$, so there are at most two diameters.
If $q=8$, minimum degree forces all four chords. Normalize
the short ones to $02,13$. The diameters $15,26$ are
excluded by $0,2,3,4,5,1,0$ and $1,3,4,5,6,2,1$.
The remaining $04,37$ leave vertices $5,6$ of degree two.
If $q=9$, its outside vertex $x$ has no consecutive or
opposite cycle neighbours. It has exactly three: an
independent four-set on $C_8$ alternates and contains
opposites. Its gap pattern is $(2,3,3)$, the only alternative
$(2,2,4)$ having opposite neighbours. Normalize
$N_C(x)=\{0,2,5\}$. The possible chords at vertex $6$
are $64,60,62$; they give respectively
\[
6,4,3,2,x,5,6;\qquad6,0,1,2,x,5,6;\qquad6,2,1,0,x,5,6.
\]
Vertex $6$ has degree two.

Finally let $c=q=9$. Distance-four chords are forbidden;
write $s_i=\{i,i+2\}$, $t_i=\{i,i+3\}$ and let $S,T$
be their index sets. Three pairwise nonconsecutive indices
in $S$ give $C_6$ by shortening three disjoint arcs.
Any five indices on $C_9$ contain three pairwise nonconsecutive
ones, so $|S|\le4$. The conflict $t_i,t_{i+2}$ above gives
$|T|\le4$. We also have
\begin{equation}\label{eq:hexagon-window53}
 j\in T\quad\Longrightarrow\quad S\subseteq\{j-1,j,j+1,j+2\}.
\end{equation}
Indeed, for $j=0$, any short chord with index $3,\ldots,7$
shortens the arc $3,4,\ldots,8,0$ to length five and closes
a $C_6$ with $03$. Reversing the containment shows that
$S\ne\varnothing$ implies $|T|\le2$, because the four
possible $T$ indices form two conflicting pairs.
Minimum degree requires five chords, so both types occur.
If $T=\{0\}$, all four indices $8,0,1,2$ of $S$ are
needed, leaving $5,6,7$ without chords. If $|T|=2$, its
indices cannot differ by two; at distance three or four
their windows in \eqref{eq:hexagon-window53} overlap in
at most one index, giving at most three chords. The only
remaining case is $T=\{0,1\}$ and $S=\{0,1,2\}$.
All chord endpoints then lie in $\{0,1,2,3,4\}$.
Every case contradicts minimum degree three.
\end{proof}

\begin{theorem}\label{thm:small-family34}
For $2\le q\le9$, $\ex(q,\mathcal H)=2q-3$.
\end{theorem}
\begin{proof}
The cases $q\le4$ are immediate. An eight-edge graph on
five vertices is $K_5$ minus two edges: adjacent missing
edges leave $K_4$, and disjoint missing edges leave $W_5$.
The five-point bound is seven. For larger $q$, a
2-connected graph has a degree-at-most-two vertex by
Lemma~\ref{lem:small-block34}, so deletion proves the
inductive bound. Otherwise each nontrivial block $D$
has at most $2(|D|-1)-1$ edges, and the block costs
$|D|-1$ sum to at most $q-1$. This proves the same bound,
also for disconnected graphs. Equality is attained by
$K_2\vee I_{q-2}$, whose cycles have length at most four
and which has only two vertices of degree at least three.
\end{proof}

Let $A_{r,s}$ consist of a triangle $abc$, an independent
$r$-set $X$ adjacent to $a,b$, and an independent $s$-set
$Y$ adjacent to $a,c$. Let $S_q$ be $K_{2,q-2}$ with one
edge added inside its larger part.

\begin{lemma}\label{lem:small-extremal39}
For $5\le q\le9$, every $\mathcal H$-free graph with
$q$ vertices and $2q-3$ edges is $A_{r,s}$ with
$r+s=q-3$, or $S_q$. Each has diameter two; at order
nine each has at least five degree-two vertices.
\end{lemma}
\begin{proof}
The block-cost calculation makes an equality graph
2-connected, and deletion gives minimum degree at least
two. For $q\ge6$, Lemma~\ref{lem:small-block34} supplies
a degree-two vertex whose deletion is another equality graph.
At $q=5$, the complement has three edges: $K_3,K_{1,3},P_4$
or $P_3\cup K_2$, apart from isolates. The star leaves
$K_4$; the other three give $A_{0,2},A_{1,1},S_5$.

Adding a degree-two vertex at $p,q$ preserves the forbidden
family exactly when the old graph has no four-edge
$p$--$q$ path: the new vertex cannot lie in $K_4$ or $W_5$.
For the displayed families the eligible pairs are
\[
\begin{array}{c|l}
 A_{r,0}\text{ or }A_{0,s}&\text{all its edges}\\
 A_{r,s},\ r,s>0&ab,ac\\
 S_q\text{ with two-part }\{p,q\}&pq.
\end{array}
\]
Here the old order is at least five. The first row is the
book $K_2\vee I_t$, $t\ge3$: leaf pairs have a four-edge
path through another leaf and both joining vertices,
whereas its edge endpoints have no such path.
For the second row, deleting $a$ leaves a double star
with centres $b,c$. Neither centre ends a three-edge
path in that tree, excluding length four for $ab,ac$.
All other pair types have the following paths
\[
\begin{array}{c|c@{\quad}c|c}
a,x&a,y,c,b,x&b,c&b,x,a,y,c\\
b,x&b,c,y,a,x&b,y&b,x,a,c,y\\
x,x'&x,b,c,a,x'&x,y&x,b,a,c,y,
\end{array}
\]
and their images under $(b,X)\leftrightarrow(c,Y)$.
The row with two $X$-vertices is used only when they exist.
For $S_q$, write its special edge $cd$ in the larger
part $L$. Distinct $x,y\in L$ have the path $x,p,z,q,y$,
where $z\in L\setminus\{x,y\}$. For
$w\in L\setminus\{c,d\}$ use $p,c,d,q,w$; for $c$
use $p,z,q,d,c$, and apply symmetry. A four-edge
$p$--$q$ path cannot avoid $cd$, since it would need a
third vertex in the two-part, and cannot use $cd$ by parity.

All eligible additions preserve the claimed families.
For the reverse implication, deleting the universal vertex $a$ of $A_{r,s}$
leaves a double star, so every cycle has length at most five.
In $S_q$, cycles avoiding $cd$ have length at most four,
and those using it have odd length at most five.
Only three vertices of $A_{r,s}$, or the four vertices
$p,q,c,d$ of $S_q$, can have degree at least three;
the latter four induce $K_4-e$. Both families are
$\mathcal H$-free. Their diameter is two, and the numbers
of degree-two vertices are at least $q-3$ and exactly
$q-4$, respectively.
\end{proof}

\subsection{The ten-point input and the extremal family}

\begin{lemma}\label{lem:ten-degree34}
Every ten-vertex $\{C_6,K_4\}$-free graph has a vertex
of degree at most three.
\end{lemma}
\begin{proof}
Suppose $\delta(F)\ge4$. If disconnected, its components
are two $K_5$'s. If it has a cutvertex, each component
after its deletion has at least four vertices, and one
has exactly four; those four vertices and the cutvertex
form $K_5$. It follows that $F$ is 2-connected.
In the nonbipartite case the two published cycle criteria
above give $C_6$. In the bipartite case the part sizes
are $(4,6)$ or $(5,5)$. The first forces $K_{4,6}$;
the second is $K_{5,5}$ minus a matching and contains
$C_6$ on any three vertices from each part.
\end{proof}

\begin{lemma}\label{lem:ten-completion41}\label{lem:hexagon-finite53}
Every ten-vertex $\mathcal H$-free graph with at least
seventeen edges has a vertex of degree at most two.
\end{lemma}
Section~\ref{sec:tenproof} gives the finite check.
Lemma~\ref{lem:ten-degree34} reduces a counterexample
to a degree-three vertex. Its neighbourhood is, up to
isomorphism, $I_3$, $K_2\cup K_1$ or $P_3$. The three corresponding
certificates in Table~\ref{tab:cases} exclude these cases using
only the graph conditions. Proposition~\ref{prop:diamonds52}
gives a sixteen-edge ten-vertex example of minimum degree three,
showing sharpness.

\begin{theorem}\label{thm:family42}
\[
 \ex(q,\mathcal H)=2q-3\quad(2\le q\le11),
 \qquad \ex(12,\mathcal H)\le22.
\]
\end{theorem}
\begin{proof}
Orders at most nine were settled above. At order ten,
eighteen edges would force minimum degree three by the
nine-point bound, contrary to Lemma~\ref{lem:ten-completion41}.
The bound is seventeen. At order eleven, the cycle--star
theorem gives at most twenty edges. At equality the
minimum degree is at least three, and deleting a degree-three
vertex $v$ leaves a ten-point seventeen-edge graph $H$.
The preceding lemma gives a vertex $w$ of degree at most two
in $H$; the nine-point bound makes its degree exactly two.
The equality graph $H-w$ has at least five degree-two
vertices. Restoring $w$ preserves at least three of them
and adds a fourth. The three neighbours of $v$ cannot
raise all four degrees, a contradiction. The
eleven-point bound is nineteen. A degree-at-most-three
deletion gives the twelve-point bound $19+3=22$.
For every $q\le11$, the book $K_2\vee I_{q-2}$ attains
the claimed value.
\end{proof}

\subsection{Edge bounds from dense subgraphs}

\begin{lemma}\label{lem:green-core}
In a $C_6$-free graph, a five-set $Q$ of minimum internal
degree at least three has no external $Q$-path of length
two, three or four.
\end{lemma}
\begin{proof}
Its graph contains $K_5-\{12,34\}$. Representatives of
its three pair types have paths of lengths two, three,
four as follows:
\[
\begin{array}{c|ccc}
1,2&132&1352&13542\\
1,3&153&1423&14523\\
1,5&135&1325&13245.
\end{array}
\]
Symmetry supplies all pairs. Any external path of length
$r=2,3,4$ closes a core path of length $6-r$ to $C_6$.
\end{proof}

Put $J_r=K_2\vee(K_2\cup I_{r-4})$ for $r\ge4$.

\begin{lemma}\label{lem:book-core33}
A $\{C_6,W_5\}$-free graph containing $K_4$ has an
induced core $J_r$ with no external core path of
length two, three or four.
\end{lemma}
\begin{proof}
Start with a clique $abcd$. An outside vertex has at most
two clique neighbours, since three give $W_5$. If none
has two, the clique itself is the required core: its
internal paths of lengths two and three exclude external
paths of lengths four and three.
Otherwise take $p$ with neighbours $a,b$. Every other
outside vertex with two clique neighbours uses $a,b$:
the alternatives $a,c$ and $c,d$ give respectively
$p,b,d,c,x,a,p$ and $p,a,c,x,d,b,p$. Two such vertices
$p,x$ are nonadjacent, or $p,x,a,c,d,b,p$ is $C_6$.
They and the original clique therefore induce $J_r$.
Every pair of this core has paths of lengths two and three,
and every pair except $a,b$ also has length four:
\[
\begin{array}{c|ccc}
a,b&acb&acdb&--\\
a,c&abc&abdc&apbdc\\
c,d&cad&cabd&capbd\\
a,p&abp&acbp&acdbp\\
c,p&cap&cabp&cdabp\\
p,x&pax&pabx&pacbx.
\end{array}
\]
Apply clique symmetries, using the last row only when
two added vertices exist. Complementary external paths
would give $C_6$. Finally every common neighbour of $a,b$
has already been included, excluding the remaining
external two-edge path.
\end{proof}

\begin{lemma}\label{lem:small-wheel33}\label{lem:small-block-bound37}
Every $\{C_6,W_5\}$-free graph of order $4\le q\le9$
has at most $2q-2$ edges. Every 2-connected $C_6$-free
graph of order $6\le q\le10$ has at most $2q-2$ edges.
Both bounds are attained by $J_q$.
\end{lemma}
\begin{proof}
For the first assertion the four- and five-point bounds
are six and eight; a nine-edge five-point graph contains
$W_5$. Induct using Lemma~\ref{lem:small-block34} in
the 2-connected case, and sum twice the block costs
otherwise. For the second assertion at $q\le9$, only
graphs containing $W_5$ remain. Its five-set excludes
external paths of lengths two through four. The general
attachment bound forces $q\ge9$, and at $q=9$ gives
at most $10+\binom32+2=15$ edges.

At $q=10$, the same argument gives at most
$10+\binom42+2=18$ edges if $W_5$ occurs. Otherwise,
if $K_4$ occurs, take the enlarged $J_r$ core. A proper
core has $10-r\ge4$, so $r=4,5,6$, and gives
\[
 e(F)\le2r-2+\binom{9-r}{2}+2\in\{18,16,15\}.
\]
If it is the whole graph there are eighteen edges.
If both $K_4,W_5$ are absent, Theorem~\ref{thm:family42}
gives seventeen. Finally $J_q$ has $2q-2$ edges. A cycle
uses at most two components after deleting its joining
pair, so has length at most five. Only four vertices
have degree at least three, excluding $W_5$.
\end{proof}

\begin{theorem}\label{thm:ordinary37}
\[
\begin{array}{c|rrrr}
q&9&10&11&12\\\hline
\ex(q,\{C_6,K_5\})&18&19&21&24.
\end{array}
\]
Every ten-point equality graph has a $K_5-e$ block.
\end{theorem}
\begin{proof}
Blocks of order at most ten other than five contribute
at most twice their cost; a five-block contributes at
most nine, or twice its cost plus one. Total cost is
at most $q-1$. At orders nine and ten, the 2-connected
bounds are sixteen and eighteen. Otherwise at most one
five-block gives seventeen and nineteen, while two
five-blocks use cost eight and contribute at most eighteen,
with at most one further edge at order ten. A ten-point
nineteen-edge graph must have a nine-edge five-block,
since all other blocks contribute at most twice their cost.

At order eleven, a graph not 2-connected has at most
$2\cdot10+1=21$ edges with at most one five-block;
two such blocks leave cost two and give at most $9+9+3=21$.
If a 2-connected graph had at least twenty-two edges,
a degree-at-most-three deletion and the ten-point bound
force exactly twenty-two, with a degree-three vertex
whose deletion leaves nineteen edges. Its $K_5-e$ block
is a dense five-set in the original graph; the attachment
bound gives only $9+\binom52+2=21$ edges. At order twelve
the cycle--star deletion gives $21+3=24$.
For equality, take two $K_5-e$'s sharing one vertex and
attach there respectively nothing, $K_2,K_3,K_4$.
All cycles lie in blocks of order at most five.
\end{proof}

\begin{lemma}\label{lem:k5-block37}
A 2-connected $C_6$-free graph of order $q\le12$
containing $K_5$ has $q=5$, or $q=10,11,12$ with at
most $16,19,23$ edges, respectively.
\end{lemma}
\begin{proof}
A proper complete five-set excludes external paths of
lengths two through five. The general attachment theorem
with $\ell=5$ gives $q-5\ge5$ and
$e(F)\le10+\binom{q-7}{2}+3$.
\end{proof}

\begin{theorem}\label{thm:green-component37}
If a twelve-point $C_6$-free graph $F$ satisfies
$\lambda(F-S)\ge8-|S|$ for every $|S|\le2$, then
$e(F)\le24$.
\end{theorem}
\begin{proof}
For a 2-connected graph use Theorem~\ref{thm:ordinary37}
when $K_5$ is absent, or Lemma~\ref{lem:k5-block37}
otherwise. An eleven-vertex proper block contributes
at most twenty-one edges, with at most one elsewhere.
If the largest block has order $6\le b\le10$, it has
at most $2b-2$ edges. The remaining cost is at most
$12-b\le6$; at most one five-block fits, and all remaining
blocks contribute at most twice their cost with an
extra two for that five-block. It follows that
$e(F)\le2b-2+2(12-b)+2=24$.

If all blocks have order at most five, at most one
five-block gives $2\cdot11+2=24$. Two five-blocks use
cost eight and contribute at most twenty edges. More
than twenty-four edges require at least five from the
remaining cost three, which must therefore form one
four-block. The graph is connected with exactly
three blocks of orders $5,5,4$. Deleting their at most
two cutvertices leaves components of order at most four,
contrary to the hypothesis.
\end{proof}

\begin{lemma}\label{lem:eleven-wheel40}
\[
 \ex(10,\{C_6,W_5\})=18,\qquad
 \ex(11,\{C_6,W_5\})=20.
\]
\end{lemma}
\begin{proof}
At order ten, use the 2-connected block bound or sum
twice the costs of the smaller blocks. At order eleven,
suppose there are twenty-one edges, deleting excess
edges if needed. The ten-point bound gives minimum
degree at least three, and the block-cost bound forces
2-connectivity. Without $K_4$, Theorem~\ref{thm:family42}
gives only nineteen edges. Otherwise take the enlarged
$J_r$ core. It is proper because $J_{11}$ has degree-two
vertices. The exterior degree bound in
Theorem~\ref{thm:active-budget52} gives $11-r\ge6$,
so $r=4,5$. At $r=5$ the ordinary attachment bound gives
$8+\binom52+2=20$ edges. At $r=4$ the complete core also
forbids length-five external paths. Since $w=7,d=3$ and
$w\ge td+1$, necessarily $t=2$. Substitute these values
in \eqref{eq:active-five52}: $z_*=1$ gives $m_X\le12$,
and the whole graph has at most eighteen edges.
Both cases contradict twenty-one. The graphs $J_{10}$
and $J_{11}$ attain the bounds.
\end{proof}
\section{Small vertex sets in graphs with no eight-cycle}\label{sec:blue53}
Throughout this section $B$ has twelve vertices, contains no $C_8$,
and its complement contains no $K_{4,5}$. The reductions below do not require any additional condition on seven-sets.

\begin{lemma}\label{lem:expansion53}
Every four-set of $B$ has at least four external neighbours.
For $A\subseteq V(B)$ with $|A|\leq2$, the graph $B-A$ has a
component of order at least $9-|A|$.
\end{lemma}
\begin{proof}
A four-set with at most three external neighbours has at least
five common non-neighbours. For the second assertion put
$n=12-|A|\geq10$. A union of components of $B-A$ of size
between four and $n-4$ has no edges to its complement, giving
the forbidden $K_{4,5}$, since at least one of the two sides
has order at least five. If every component has at most three
vertices, collect components until the union first reaches order
four; it has at most six vertices and gives the same contradiction.
The largest component has at least $n-3$ vertices.
\end{proof}

\begin{lemma}\label{lem:root-or-core53}
If $\delta(B)\geq3$,
then $B$ is connected, and at least one of the following alternatives holds:
\begin{enumerate}
\item $B$ is $2$-connected;
\item there are vertices $z,a,b,c$ inducing $K_4$, with
      $N_B(a)=\{z,b,c\}$, $N_B(b)=\{z,a,c\}$ and
      $N_B(c)=\{z,a,b\}$. In particular these three vertices
      have degree three.
\end{enumerate}
If $\delta(B)\geq4$, only the first alternative is possible.
\end{lemma}
\begin{proof}
When $\delta(B)\geq3$, a component outside the largest component
would have at most three vertices by Lemma~\ref{lem:expansion53},
contradicting its minimum degree. It follows that $B$ is connected.
If $z$ is a cutvertex, every component of $B-z$ has at least
three vertices, whereas one has at least eight. Since $|B-z|=11$,
the component orders are exactly eight and three. Every vertex
of the three-component must meet its two partners and $z$, giving
the stated $K_4$ and proving the last assertion.
\end{proof}

\begin{lemma}\label{lem:short-ears53}
If $B$ is $2$-connected and $\delta(B)\geq3$, it has a cycle of length at least nine.
\end{lemma}
\begin{proof}
Dirac's theorem gives a cycle of length at least six. Suppose a longest
cycle $C$ has length $q\in\{6,7\}$, and label it cyclically
$0,1,\ldots,q-1$. Any external path with distinct ends $a,b$ on
$C$ has length at most their shorter cyclic distance, and so at most
three: otherwise it and the longer arc would exceed $C$.

Every component outside $C$ is a singleton or an edge. Here are the
details of this observation about short external paths. A cycle in an outside
component would have two disjoint connections to $C$, by
$2$-connectivity. Joining them through a longer arc of that cycle
would give an external path of length at least four. An outside
component is a tree. In a tree of order at least three, choose two leaves at
distance at least two. Each leaf has at least two neighbours on
$C$, by minimum degree three. Choosing distinct cycle neighbours
at the two ends gives an external path of length at least four,
again a contradiction.

An outside singleton has exactly three cycle neighbours, independent
along $C$. The endpoints of an outside edge each have exactly two
cycle neighbours, and these are the same pair at cyclic distance
three. To see the last assertion, distinct neighbours belonging to
opposite endpoints must have cyclic distance three; the independent
neighbour sets can therefore each have at most two vertices, and
two such sets must coincide.

Two outside singletons must have the same triple of neighbours.
For $q=6$ the two possible triples are $024$ and $135$, and distinct
triples give $u0123v54u$. For $q=7$, normalize the first triple
to $024$. Reflection $i\mapsto4-i$ reduces the other triples to
$025$, $035$, or $135$. The respective eight-cycles are
$u065v234u$, $u0123v54u$, and $u0123v54u$.

For $q=6$, an edge with pair $03$ and a singleton with triple
$024$ give the eight-cycle $0uv32w450$; reflection covers triple
$135$. The outside components are either six singletons or
three edges. In the first case their common triple has a complement
of three cycle vertices; four outside vertices are missed by those
three and the other two outside vertices. In the second case all
edge pairs coincide: different pairs $03$ and $14$ give the
eight-cycle $0uv34xy10$, and reflection covers the remaining pair.
The four cycle vertices outside the common pair are missed by all
six outside vertices. Both alternatives give a complementary
$K_{4,5}$.

For $q=7$, five singleton components with a common triple are
likewise missed by the four other cycle vertices. Otherwise an
outside edge and a singleton both occur. Normalize the edge pair
to $03$. The following cycles, together with reflection
$i\mapsto3-i$, force every singleton triple to be $035$:
\[
\begin{array}{c|c}
\text{triple}&\text{eight-cycle}\\\hline
024&012w43uv0\\
025&012w543u0\\
146&01w6543u0
\end{array}
\]
Every outside edge consequently has pair $03$, the only
distance-three pair inside $035$. The same reflection and the
following cycles exclude all cycle chords not incident with
$0$ or $3$:
\[
\begin{array}{c|c}
\text{chord}&\text{eight-cycle}\\\hline
14&0145w3uv0\\
15&065123uv0\\
16&016543uv0\\
46&0123465w0
\end{array}
\]
After deleting $0,3$, one outside edge gives two edge components
and a star on six vertices; two outside edges give three edge
components and a star on four vertices. In either case a union
of components of order four is missed by the other six vertices,
again yielding $K_{4,5}$ in the complement. The absence of $C_8$
now proves the asserted lower bound on the longest cycle.
\end{proof}

\begin{lemma}\label{lem:ten-chords53}
A ten-vertex graph containing a Hamilton cycle and containing
neither $C_8$ nor $C_9$ has at most fifteen edges.
\end{lemma}
\begin{proof}
Label the cycle modulo ten. The only possible chords are
$s_i=\{i,i+4\}$ and $t_i=\{i,i+5\}$, with $t$-indices modulo
five. The pairs $s_0,s_2$ and $t_0,t_2$ give the eight-cycles
$043267890$ and $054327890$. The selected $s$-indices are
independent in two five-cycles, and selected $t$-indices are
independent in a five-cycle: there are at most four and two,
respectively. Six chords would therefore require two diameters;
their indices are adjacent modulo five, so normalize them to
$t_0,t_1$. The cycle $0432167890$ forbids $s_0,t_1$ together.
Reflection $i\mapsto4-i$ also forbids $s_0,t_3$ together.
Rotating gives the rule that $s_i$ excludes $t_{i+1},t_{i+3}$.
With $t_0,t_1$ present, only $i\equiv1\pmod5$ survive, allowing
at most two $s$-chords instead of four. There are at most five chords.
\end{proof}

\begin{theorem}\label{thm:fixed-nine53}
If $B$ is $2$-connected, $\delta(B)\geq3$, and $e(B)\geq23$,
then $B$ contains $C_9$.
\end{theorem}
\begin{proof}
Lemma~\ref{lem:short-ears53} gives a cycle of length at least nine.
Suppose $C_9$ is absent. On a ten-cycle the induced edge count
is at most fifteen by Lemma~\ref{lem:ten-chords53}. An outside
vertex cannot meet cycle vertices at distance three or four,
which would give $C_9$ or $C_8$. After fixing one neighbour at
$0$, the remaining candidates are $1,2,5,8,9$; their allowed-pair
graph is the path $2,1,9,8$ and the isolated vertex $5$.
Each of the two outside vertices has at most three cycle
neighbours, giving $e(B)\leq15+3+3+1=22$. This excludes $C_{10}$.

On an eleven-cycle only distance-five chords remain. The eleven
rotations of $0\,1\,2\,3\,4\,9\,10\,5\,0$ each require one of their three chords
to be missing. Each possible chord occurs in three rotations,
so at least four of the eleven chords are absent. There are at
most eighteen induced edges. The outside vertex has at most three
cycle neighbours: fixing a neighbour at $0$, the remaining
candidates $1,2,9,10$ form only the path $2,1,10,9$ under the
allowed-pair relation. We obtain $e(B)\leq21$, excluding $C_{11}$.
Finally, a twelve-cycle can now have only its six diameters,
because every other chord produces one of $C_8,C_9,C_{10},C_{11}$.
It would give at most eighteen edges. All alternatives contradict
$e(B)\geq23$.
\end{proof}

\subsection{The four cases checked by computer}
For a graph $H$ and $k\ge3$, let $J_{k-2}(H)$ join two distinct
vertices when $H$ contains a path of length $k-2$ between them.
If a new vertex $v$ has neighbourhood $P\subseteq V(H)$, then
$H+v$ is $C_k$-free exactly when $H$ is $C_k$-free and $P$ is
independent in $J_{k-2}(H)$. Every missing edge incident
with $v$ creates a $C_k$ exactly when this independent set is
maximal. Indeed, cycles through $v$ correspond to such paths
between two neighbours, and adding $vw$ closes a cycle exactly
when $w$ has a neighbour in $P$ in $J_{k-2}(H)$.
This observation describes both the exclusion and the saturation
conditions for a deleted vertex, independently of the order of $H$.

\begin{lemma}\label{lem:blue-finite53}
No twelve-vertex graph $F$ with at least twenty-three edges,
no $C_8$, no $K_{4,5}$ in its complement, and at least two edges
on every seven-set has any of the following properties:
\begin{enumerate}
\item it has minimum degree one and a vertex $v$ of degree one such that
      adding any missing edge incident with $v$ creates a $C_8$;
\item it has minimum degree two and a vertex of degree two with the same property;
\item it has minimum degree at least three and a leaf $K_4$
      as described in Lemma~\ref{lem:root-or-core53};
\item it has minimum degree at least three and contains $C_9$.
\end{enumerate}
\end{lemma}
\begin{proof}
Section~\ref{sec:octcases} gives the formulas for the four cases.
The inputs and checked certificates are in the reproduction archive
(see Table~\ref{tab:cases}). In the first
two cases the preceding observation uses six-edge paths;
the remaining cases fix respectively a leaf clique and a nine-cycle.
The encodings retain every graph with the stated properties.
\end{proof}

\begin{theorem}\label{thm:blue-witness53}
Every twelve-vertex $C_8$-free graph with at least twenty-three
edges has either a four-set with at most three external neighbours
or a seven-set spanning at most one edge.
\end{theorem}
\begin{proof}
Suppose neither of these two kinds of vertex sets exists. The absence of the first kind of set is
equivalent to excluding $K_{4,5}$ in the complement. Add edges
while preserving $C_8$-freeness until the graph is saturated.
Both conditions on vertex sets and the edge lower bound are preserved.
A saturated graph is connected, since adding an edge between
components creates no cycle, so its minimum degree is positive.
Minimum degree one or two is excluded by the first two cases
of Lemma~\ref{lem:blue-finite53}. Otherwise
Lemma~\ref{lem:root-or-core53} supplies either a leaf $K_4$ or
2-connectivity; in the latter case Theorem~\ref{thm:fixed-nine53}
supplies $C_9$. The last two computed cases finish the proof.
\end{proof}

\begin{corollary}\label{cor:blue-colour53}
In every avoiding colouring of $K_{12}$, the blue graph has
at most twenty-two edges.
\end{corollary}
\begin{proof}
A four-set with at most three blue external neighbours gives
a blue-free $K_{4,5}$, contrary to Lemma~\ref{lem:k45}.
A seven-set with at most one blue edge gives a blue-free
$K_7-e$, contrary to Lemma~\ref{lem:k7-minus}.
Apply Theorem~\ref{thm:blue-witness53}.
\end{proof}
\section{A maximal hexagon-free colour class}
\label{sec:green-short53}

Write $R,G,B$ for the red, green and blue graphs of an avoiding
colouring of $K_{12}$. They contain no $C_4,C_6,C_8$,
respectively. The only blue structural input in this section is
\begin{equation}\label{eq:blue-input53}
 e(B)\le22\qquad\hbox{for every avoiding colouring.}
\end{equation}
This is Corollary~\ref{cor:blue-colour53}. We use the known values
$\ex(11,C_4)=18$ and $\ex(12,C_4)=21$ from the extremal tables~\cite{McKay}.

The established arrow relations imply
\begin{equation}\label{eq:green-components53}
 \lambda(G-S)\ge8-|S|\qquad(|S|\le2),
\end{equation}
where $\lambda$ denotes the largest component order. Here only
$K_{5,5}\arr(C_4,C_8)$ and the consequences
$K_{4,4,2},K_{4,3,3}\arr(C_4,C_8)$ are needed.
For completeness, put $N=12-|S|$. A component union of order
between $5$ and $N-5$ would give a green-free $K_{5,5}$.
Without a component of order $N-4$, every component has order
at most four. The partitions with no such union are
\[
\begin{array}{c|l}
N&\text{component orders}\\\hline
12&(4,4,4)\\
11&(4,4,3)\\
10&(4,4,2),(4,3,3),(4,2,2,2),(3,3,3,1),(2,2,2,2,2).
\end{array}
\]
Each can be grouped into a green-free $K_{4,4,2}$ or
$K_{4,3,3}$, a contradiction.
The hexagon component bound, Theorem~\ref{thm:green-component37},
now gives $e(G)\le24$. Consequently
\begin{equation}\label{eq:profiles53}
 (e(R),e(G),e(B))\in\{(21,24,21),(20,24,22),(21,23,22)\}.
\end{equation}

Choose an avoiding colouring maximizing $e(G)$. Adding any
missing green edge must create a green $C_6$: removing that
edge from its former colour cannot create a forbidden cycle.
Its endpoints have a green path of length five. In
particular, $G$ is connected and every block of order at most
five is complete. We call this property \emph{green saturation}.

\subsection{Two red edge restrictions}

\begin{lemma}\label{lem:red-restrictions53}
Let $F$ be a $C_4$-free graph on twelve vertices.
\begin{enumerate}
\item If $e(F)=21$, then its degrees are $3^6,4^6$ and
      it has no independent five-set.
\item Suppose $Q$ is an independent four-set and distinct
      $a,b,u\notin Q$ satisfy
      $N_F(a)\cup N_F(b)\subseteq Q$ and
      $N_F(u)\cap Q=\varnothing$. Then $e(F)\le19$.
\end{enumerate}
\end{lemma}
\begin{proof}
We first record $\ex(6,C_4)\le7$. The common-neighbour
inequality $\sum_v\binom{d(v)}2\le\binom n2$ gives
$\ex(5,C_4)\le6$. An eight-edge graph on six vertices
would therefore have minimum degree two. A degree-$d$
vertex has a matching in its neighbourhood, and every
vertex outside its closed neighbourhood meets that
neighbourhood at most once. For $d=4,5$ this bounds the
total by
$d+\lfloor d/2\rfloor+(5-d)+\binom{5-d}{2}=7$.
The only remaining degree sequence is $3^4,2^2$.
At a degree-three vertex the degrees of its neighbours
sum to at most $3+2+2=7$, so it has at least two
degree-two neighbours. The four degree-three vertices
would require eight incidences with vertices of total
degree four, a contradiction.

For (1), the eleven-vertex extremal bound gives
$\delta(F)\ge3$. At a degree-$d$ vertex the same
neighbourhood observations give
\[
 2d-2\lfloor d/2\rfloor\le
 e_F(N(v),V(F)\setminus N[v])\le11-d.
\]
It follows that $d\le5$. At $d=5$, equality forces two neighbourhood
edges and six crossing edges; the remaining six vertices
would have eight edges. Every degree is three or
four, and the degree sum gives six of each.

Suppose $A$ is an independent five-set. Put
$D=V(F)\setminus A$ and $b_v=|N_F(v)\cap A|$ for $v\in D$.
Then
\[
 k=\sum_{v\in D}b_v\ge15,\qquad
 \sum_{v\in D}\binom{b_v}{2}\le10.
\]
Convexity excludes $k\ge16$, so $k=15$, all five vertices
of $A$ have degree three, and $H=F[D]$ has six edges.
Their neighbourhood triples use fifteen distinct pairs
of $D$. Let $L$ consist of the six unused pairs, so
$d_L(v)=6-2b_v$. No $b_v$ is zero, since six remaining
values summing to fifteen already have binomial sum at
least twelve. The only patterns are
$(3,2^6)$ and $(3^2,2^4,1)$.

In the first pattern $L=C_6\cup K_1$: its only other
possible form is $2K_3\cup K_1$, when every neighbourhood
triple must contain the isolate, contrary to its value
$b_v=3$. In the second pattern $L$ is two triangles sharing
a vertex $w$, together with two isolates, as follows
immediately from its degrees $4,2^4,0^2$.
The endpoints of each two-edge path in $H$ must be adjacent
in $L$, or a common neighbour in $A$ completes a $C_4$.
We obtain $\Delta(H)\le2$ in the first pattern. In the second,
only $w$ could have degree three in $H$, by $\Delta(F)\le4$;
its neighbours would give a triangle of $L$ avoiding $w$,
which does not exist. Again $\Delta(H)\le2$.

A six-edge graph of maximum degree two on seven vertices
has exactly one path component, with all other components
cycles. An isolate $p$ of $L$ has $d_H(p)\le1$, and its
$H$-neighbours have degree at most one. The path
component is an isolate or an edge. In the isolate case,
which is possible only in the first pattern, the remaining
six vertices give $C_6$ or $2C_3$ in $H$; their two-edge
paths require triangles in $L=C_6\cup K_1$. In the edge
case the remaining $C_5$ similarly requires a $C_5$ in
$L$. Both are impossible, proving (1).

For (2), it suffices to exclude exactly twenty edges,
since deleting edges preserves the hypotheses. Then
$\delta(F)\ge2$ by the eleven-vertex bound. Write
$A=N_F(a)$, $D=N_F(b)$, and
$W=V(F)\setminus(Q\cup\{a,b,u\})$, so $|W|=5$.
The sets $A,D$ meet at most once; their sizes are therefore
$(2,3)$ or $(2,2)$, up to interchange. With
$r_w=|N_F(w)\cap Q|$, pair counting gives
\[
 \binom{|A|}{2}+\binom{|D|}{2}
       +\sum_{w\in W}\binom{r_w}{2}\le6.
\]
Using $r\le1+\binom r2$, at most twelve edges meet $Q$
in the first case and at most thirteen in the second.
All other edges lie on $W\cup\{u\}$, so there are at most
seven. Twenty edges can occur only in the second case,
with equality throughout: four vertices of $W$ have
distinct two-element neighbourhoods in $Q$, and the fifth,
$z$, has one neighbour.
Join two vertices of $W$ in a graph $L$ when these
neighbourhoods are disjoint. Among the four pair vertices
$L$ is a matching; $z$ meets exactly one endpoint of each
matching edge, so $L$ is a forest. Every two-edge path
in $F[W\cup\{u\}]$ with endpoints in $W$ must have
its endpoints adjacent in $L$. It follows that $d_{F[W\cup\{u\}]}(u)
\le2$ and $\Delta(F[W])\le2$. Five edges on $W$ would
give $C_5$, whose distance-two pairs would force a $C_5$
in $L$. Therefore this six-set has at most $4+2=6$
edges, the final contradiction.
\end{proof}

\subsection{Removing five-cliques}

Put $J_r=K_2\vee(K_2\cup I_{r-4})$.
Recall the proved hexagon bounds: a 2-connected $C_6$-free
block of order $6\le r\le10$ has at most $2r-2$ edges;
a $K_5$-free graph on eleven vertices has at most twenty-one
edges; and a 2-connected block containing $K_5$ has order
five or order $10,11,12$, with at most $16,19,23$ edges,
respectively. These are
Lemma~\ref{lem:small-block-bound37},
Theorem~\ref{thm:ordinary37} and
Lemma~\ref{lem:k5-block37}.

\begin{lemma}\label{lem:no-green-k5-53}
The chosen green graph is $K_5$-free and 2-connected.
\end{lemma}
\begin{proof}
At red total twenty-one, part (1) of
Lemma~\ref{lem:red-restrictions53} already excludes a
green $K_5$. By \eqref{eq:profiles53}, only the profile
$(20,24,22)$ remains. Suppose $e(G)=24$ and $K_5\subseteq G$.
The block bounds above exclude 2-connectivity. If $b$ is
the largest block order, $b=11,10,9$ give at most
$21+1,18+3,16+6$ edges. At $b=6,7$, the remaining block
cost is six or five, giving at most thirteen or eleven
further edges; both totals are at most twenty-three.
Here the cost of a block $D$ is $|D|-1$, and total cost
is eleven because $G$ is connected.

At $b=8$, equality requires an eight-vertex block with
fourteen edges and a $K_5$, sharing one vertex. That block
is $J_8$: it cannot contain $W_5$, since the dense-five-set
path lemma and the attachment bound would require at least
four vertices outside that five-set. Without $K_4$ it has
at most thirteen edges by the hexagon-family bound.
An enlarged proper $J_r$ core, supplied by
Lemma~\ref{lem:book-core33}, must have $r=4$ and gives
at most $6+\binom32+2=11$ edges. Its core is all of
$J_8$.

If $b\le5$, green saturation makes all blocks complete.
Twenty-four edges force exactly $K_5,K_5,K_3,K_2$.
The triangle and bridge cannot be adjacent blocks: between
their nonshared vertices no path has length five, contrary
to saturation. If the triangle lies between the two
five-cliques in the block tree, delete its two attachment
vertices. Otherwise it is a leaf attached at $v$ to one
five-clique; delete $v$ and the first cutvertex towards the
other five-clique, counting a repeated vertex only once.
Every remaining component has at most five vertices in
either case, even with the bridge, contradicting
\eqref{eq:green-components53}.

Consequently $G$ is a $K_5$ and $J_8$ sharing one vertex
$u$. In $J_8$, call its joining pair $a,b$ and its special
edge $cd$. If $u$ is a joining vertex or one of the four
independent vertices, deleting $a,b$ leaves largest
component of order at most five. It follows that $u$ is an endpoint
of $cd$. Write the five-clique as $Q\cup\{u\}$.
In $R$, $Q$ is independent,
$N_R(a)\cup N_R(b)\subseteq Q$, and $N_R(u)\cap Q$
is empty. Part (2) of Lemma~\ref{lem:red-restrictions53}
gives $e(R)\le19$, contradicting the profile.

Now every block of order at most five is complete and has
order at most four. If $G$ is not 2-connected, an eleven-block
gives at most $21+1=22$ edges. Otherwise each block has order
at most ten and at most twice its cost, so again $e(G)\le22$.
Both contradict $e(G)\ge23$.
\end{proof}

\subsection{Short block chains in dense graphs}

For $r=4,5$, let $D_r(a,b;P)$ denote $K_r-ab$, with
$P$ its other $r-2$ vertices.

\begin{lemma}\label{lem:green-chain53}
If a green five-set $Q$ has minimum internal degree three,
then $G[Q]=D_5(a,b;P)$, its only active vertices are $a,b$,
and $G-Q$ is connected. After deleting $P$, the remaining
graph $H$ has an $a$--$b$ block chain of the following form:
\[
\begin{array}{c|c|l}
e(G)&e(H)&\text{blocks, in some order}\\\hline
24&15&D_5,D_4,K_2\\
23&14&D_5,K_3,K_2,K_2.
\end{array}
\]
The terminals of every $D_r$ block are its hole endpoints.
\end{lemma}
\begin{proof}
The dense-five-set path lemma
(Lemma~\ref{lem:green-core}) excludes external $Q$-paths
of lengths two through four. Since $K_5$ is absent,
Corollary~\ref{cor:small-active52}(1) gives exactly two
active vertices, say $a,b$. Each missing core edge has a
five-edge path by saturation. It cannot stay in $Q$, and
any external excursion already uses five edges. Its
endpoints must therefore be $a,b$. There is exactly
one hole. Every component outside $Q$ meets both active
vertices by 2-connectivity and requires at least four
internal vertices on a $Q$-path. Seven outside vertices
allow only one such component.

The graph $H=G-P$ has nine vertices and $e(G)-9$ edges.
Every $a$--$b$ path in $H$ has length at least five, and
$H+ab$ is 2-connected, since the deleted core may be
replaced by $ab$ in connectivity tests. Its block
tree is a chain with terminals $a,b$. There is more than
one block: a single 2-connected nine-vertex block would
have two internally disjoint $a$--$b$ paths of length
at least five, requiring at least ten vertices.

The block edge caps at orders $2,\ldots,8$ are
$1,3,6,9,10,12,14$. Their costs sum to eight, and the
partitions with an edge cap at least fourteen are
\[
\begin{gathered}
(8,2),(7,3),(7,2,2),(6,4),(6,3,2),(5,5),\\
(5,4,2),(5,3,3),(5,3,2,2),(4,4,3),(4,4,2,2).
\end{gathered}
\]
Terminal distance is one in a triangle and at most two
in a block of order four or five. It is also at most two
at order six: two internally disjoint paths of length
at least three would form a $C_6$. The patterns
$(6,4),(6,3,2),(5,5),(5,3,3)$ have total distance at most four.

A seven- or eight-block contains no $W_5$ by the attachment
bound. If it contains $K_4$, its enlarged $J_r$ core is
either the whole block or, only at order eight, a proper
four-core giving at most eleven edges. Consequently a
seven-block with at least eleven edges, or an eight-block
with at least thirteen, is $J_7,J_8$ or a hexagon-family
equality graph from Lemma~\ref{lem:small-extremal39}.
All have diameter two. This excludes $(8,2),(7,3),(7,2,2)$.
In $(4,4,3)$ the required distance needs a hole in both
four-blocks, leaving at most thirteen edges; in $(4,4,2,2)$,
fourteen edges force both four-blocks complete and distance four.

For $(5,4,2)$ both larger blocks have nonadjacent terminals,
so there are at most $9+5+1=15$ edges. Equality gives the
first row. At fourteen edges, fill a missing edge other
than the terminal hole in the deficient block. A cycle
within that block has length at most five; a cycle leaving
it traverses the restored $D_5$ and the whole chain,
with length at least $2+2+2+1=7$. This contradicts saturation.
Finally $(5,3,2,2)$ has at most fourteen edges, and equality
gives exactly the second row.
\end{proof}

\begin{lemma}\label{lem:no-dense-green53}
The chosen green graph contains neither $K_5-e$ nor $W_5$.
\end{lemma}
\begin{proof}
At twenty-four edges, restore the core in
Lemma~\ref{lem:green-chain53}. The four pieces around a
cycle are $D_5,D_5,D_4,K_2$, with the two $D_5$ pieces
adjacent or opposite. On junctions $a,b,c,d$ and private
sets $P,Q,L$ of sizes $3,3,2$, the two possibilities are
\[
\begin{aligned}
D_5(a,b;P)\cup D_5(b,c;Q)\cup D_4(c,d;L)\cup\{da\},\\
D_5(a,b;P)\cup D_4(b,c;L)\cup D_5(c,d;Q)\cup\{da\}.
\end{aligned}
\]
Delete $b,c$. Their complements are respectively
$K_{4,3,3}$ minus one edge between the four-part and a
three-part, and $K_{4,4,2}$ minus one edge between the
four-parts. The first contains $T_1$, and the second is
$T_2$, contradicting their arrow relations.

At twenty-three edges there are two $D_5$ pieces, one
triangle and two bridges. Denote their types by $D,T,B$.
Fixing the triangle and identifying reversal gives exactly
\[
 BBDDT,\quad BBDTD,\quad BDBDT,\quad BDDBT.
\]
Number the five junctions $0,\ldots,4$, with piece $i$
joining $i$ to $i+1$ cyclically. For the first three words,
deleting $0,3$ leaves two components of order five,
contrary to \eqref{eq:green-components53}. For $BDDBT$,
delete $1,2$. With $P,Q$ the private triples and $z$ the
private triangle vertex, the remaining graph is
$K_{\{3\}\cup Q}\cup K_{\{0,4,z\}}\cup K_P$ together
with $34$. Its complement again contains $T_1$.
No dense five-set exists, excluding both stated graphs.
\end{proof}

\subsection{The last four-clique}

The wheel-free hexagon bound in
Lemma~\ref{lem:eleven-wheel40} is $\ex(11,\{C_6,W_5\})=20$.
The cycle--star theorem (Theorem~\ref{thm:c6-star}) gives a
vertex of degree at most three in $G$. It follows that $e(G)\le20+3=23$, with equality forced
by \eqref{eq:profiles53}. Deleting any vertex and using
the same eleven-point bound now gives $\delta(G)\ge3$.

Suppose $K_4\subseteq G$. Its enlarged core $J_r$ from
Lemma~\ref{lem:book-core33} is proper, since $J_{12}$
has degree-two vertices. Theorem~\ref{thm:active-budget52}
with exterior degree at least three gives $12-r\ge6$;
so $r=4,5,6$. For $r=6$, the attachment bound gives
$e(G)\le10+\binom52+2=22$.
For $r=5$, Corollary~\ref{cor:small-active52}(1) again
forces exactly two active vertices. As in the proof of
Lemma~\ref{lem:green-chain53}, every missing core edge
must join those two vertices. The two holes of $J_5$
cannot both be that pair. Finally, at $r=4$, completeness
of the core also excludes external paths of length five.
Corollary~\ref{cor:small-active52}(2) gives $e(G)\le22$.
All cases are impossible.

We have obtained a $\{C_6,K_4,W_5\}$-free green graph
with twenty-three edges, contrary to the twelve-point
bound in Theorem~\ref{thm:family42}. Together with Theorem~\ref{thm:lower}, this proves
Theorem~\ref{thm:ramsey-final41}.
\section{Finite certificate checks}\label{sec:certificates53}
The proof uses nine finite unsatisfiability checks, grouped as
two arrow relations, three rooted ten-vertex hexagon cases, and
four twelve-vertex octagon cases. These are exactly the finite
steps stated in Lemmas~\ref{lem:three-inputs},
\ref{lem:ten-completion41}, and \ref{lem:blue-finite53}.
The coverage of the rooted and octagon cases is proved in the
preceding sections. For each case a C++14 program reconstructs
the clauses from the graph definitions and compares their complete
multiset with the archived input. A separate checker uses reverse
unit propagation (RUP) to verify every clause addition, including
the final empty clause. Table~\ref{tab:cases} lists the nine inputs.
Sections~\ref{sec:reconstruct}--\ref{sec:runs} describe the auxiliary
variables, the proof check and the reproduction procedure.
All nine checks concern individual graphs or two-colourings.

\section*{Funding}
The authors received no funding for this research.

\section*{Competing interests}
The authors declare that they have no competing interests.

\section*{Data and software availability}
The nine inputs, proof files, C++14 source code, Windows executables
and reproduction instructions are available on
\href{https://doi.org/10.5281/zenodo.23230189}{Zenodo (doi:10.5281/zenodo.23230189)}.
The source code is also available at
\url{https://github.com/jianghanxin01/RamseyC4C6C8_reproduction}.
Table~\ref{tab:cases} links each certificate to the corresponding lemma.

\section*{Use of generative AI.}
During the preparation of this work, the authors used ChatGPT-6 and Codex
to assist with developing and checking mathematical arguments,
writing and reviewing the programs, and improving the presentation.
The authors reviewed and edited the content, independently checked
the mathematical arguments and reproduced the reported computations.
They take full responsibility for the mathematical arguments,
computational results and content of the article.

\clearpage
\phantomsection

\clearpage
\appendix
\renewcommand{\thesection}{S\arabic{section}}
\renewcommand{\theHsection}{supp.\arabic{section}}
\setcounter{table}{0}
\renewcommand{\thetable}{S\arabic{table}}
\renewcommand{\theHtable}{supp.\arabic{table}}
\setcounter{equation}{0}
\renewcommand{\theequation}{S\arabic{equation}}
\renewcommand{\theHequation}{supp.\arabic{equation}}
\pdfbookmark[0]{Supplementary material}{supplement}
\begin{center}
  \Large\bfseries Supplementary proofs and computational details
\end{center}
\noindent
Sections~\ref{sec:hand-arrows} and~\ref{sec:diamonds} give the two arrow proofs and a sharp example for
Lemma~\ref{lem:ten-completion41}. Sections~\ref{sec:cases}--\ref{sec:runs} cover the nine certificate checks.

\section{Two hand arrow proofs}\label{sec:hand-arrows}

\subsection{The relation for \texorpdfstring{$K_{4,5}$}{K4,5}}
\begin{slemma}\label{supp:k45}
$K_{4,5}\arr(C_4,C_6)$.
\end{slemma}
\begin{proof}
Write the parts as $X=\{x_1,x_2,x_3,x_4\}$ and
$Y=\{y_1,\ldots,y_5\}$. Assume that the red graph has no $C_4$.
Recolour blue edges red until the red graph is maximal $C_4$-free
within $K_{4,5}$. Any blue cycle remaining after this operation was
also blue in the original colouring.

For each $j$, let $S_j=\{i:x_i y_j\text{ is red}\}\subseteq[4]$.
The $C_4$-free condition says that each two-element subset of $[4]$
occurs in at most one $S_j$. Maximality says that no element can be
added to any $S_j$ while preserving this condition. Every $S_j$
is nonempty, since adding a first element creates no repeated pair.

We classify the five sets up to permutations of $[4]$ and of the columns.
Let $s=\max_j|S_j|$.

\emph{Case $s=4$.} The other four sets are singletons. Their multiplicity
partitions are $4$, $3+1$, $2+2$, $2+1+1$, and $1+1+1+1$.
There are five cases.

\emph{Case $s=3$.} The triple $T$ is unique; let $a$ be the element
outside it. The other pairs, if present, have the form $\{a,i\}$,
$i\in T$, and are distinct. Let there be $k$ such pairs.
A singleton $\{i\}$ with $i\in T$ is maximal only if the pair
$\{a,i\}$ already occurs; a singleton $\{a\}$ is maximal only if
all three such pairs occur. So $k=0$ is impossible.
For $k=1$, all three singletons repeat its endpoint in $T$, giving
one case. For $k=2$, the two singletons either repeat one endpoint
or use both endpoints, giving two cases. For $k=3$, the remaining
singleton belongs either to $T$ or to $\{a\}$, giving two cases.
There are five cases in total.

\emph{Case $s\leq2$.} Regard the two-element sets as the edges of a
simple graph $Q$ on $[4]$. Each singleton $\{i\}$ requires
$d_Q(i)=3$: otherwise an unused pair can be added to it.
If $Q$ has at most two edges this is impossible. If it has three
edges, it must be a three-edge star, with both singletons at its centre.
If it has four edges, it must be that star plus an edge between two
leaves. The latter pair can be enlarged by the third leaf, contradicting
maximality. If it has five edges, $Q=K_4-e$.
This gives two cases. The possibility $s\leq1$ was already excluded.

The resulting twelve cases appear in Table~\ref{tab:k45-cases}.
The last column gives a blue six-cycle in each case. To check a row,
one only needs to verify that $i\notin S_j$ for each displayed edge
$x_i y_j$. This proves the lemma.
\end{proof}

\begin{table}[!htbp]
\centering
\caption{The twelve maximal red neighbourhood systems in $K_{4,5}$. Each cycle closes back to its first vertex.}\label{tab:k45-cases}
\footnotesize
\begin{tabular}{@{}ll@{}}
\toprule
$S_1,S_2,S_3,S_4,S_5$ & A blue $C_6$\\
\midrule
$\{1\},\ \{1\},\ \{1\},\ \{1\},\ \{1,2,3,4\}$ & $x_{2}\,y_{1}\,x_{3}\,y_{2}\,x_{4}\,y_{3}$\\
$\{1\},\ \{1\},\ \{1\},\ \{2\},\ \{1,2,3,4\}$ & $x_{2}\,y_{1}\,x_{3}\,y_{2}\,x_{4}\,y_{3}$\\
$\{1\},\ \{1\},\ \{1\},\ \{1,2\},\ \{1,3,4\}$ & $x_{2}\,y_{1}\,x_{3}\,y_{2}\,x_{4}\,y_{3}$\\
$\{1\},\ \{1\},\ \{2\},\ \{2\},\ \{1,2,3,4\}$ & $x_{1}\,y_{3}\,x_{3}\,y_{1}\,x_{4}\,y_{4}$\\
$\{1\},\ \{1\},\ \{2\},\ \{3\},\ \{1,2,3,4\}$ & $x_{1}\,y_{3}\,x_{3}\,y_{1}\,x_{2}\,y_{4}$\\
$\{1\},\ \{1\},\ \{1,2\},\ \{1,3\},\ \{1,4\}$ & $x_{2}\,y_{1}\,x_{3}\,y_{2}\,x_{4}\,y_{4}$\\
$\{1\},\ \{1\},\ \{1,2\},\ \{2,3\},\ \{1,3,4\}$ & $x_{2}\,y_{1}\,x_{3}\,y_{3}\,x_{4}\,y_{2}$\\
$\{1\},\ \{2\},\ \{3\},\ \{4\},\ \{1,2,3,4\}$ & $x_{1}\,y_{2}\,x_{3}\,y_{1}\,x_{2}\,y_{3}$\\
$\{1\},\ \{2\},\ \{1,3\},\ \{2,3\},\ \{1,2,4\}$ & $x_{1}\,y_{2}\,x_{3}\,y_{1}\,x_{4}\,y_{4}$\\
$\{1\},\ \{1,2\},\ \{1,3\},\ \{1,4\},\ \{2,3,4\}$ & $x_{2}\,y_{1}\,x_{3}\,y_{2}\,x_{4}\,y_{3}$\\
$\{1\},\ \{1,2\},\ \{2,3\},\ \{2,4\},\ \{1,3,4\}$ & $x_{1}\,y_{3}\,x_{4}\,y_{1}\,x_{3}\,y_{4}$\\
$\{1,2\},\ \{1,3\},\ \{2,3\},\ \{1,4\},\ \{2,4\}$ & $x_{1}\,y_{3}\,x_{4}\,y_{1}\,x_{3}\,y_{5}$\\
\bottomrule
\end{tabular}
\end{table}

\subsection{The relation for \texorpdfstring{$K_7-e$}{K7 minus one edge}}
\begin{slemma}\label{supp:k7-minus}
$K_7-e\arr(C_4,C_6)$.
\end{slemma}
\begin{proof}
Suppose otherwise, using red and green for the two colours.
Adding the missing edge in green, and using $R(C_4,C_6)=7$~\cite{Radziszowski},
gives a green six-cycle through that edge. Label its remaining
path $123456$, so the missing edge is $16$ and vertex $7$
is outside the path. Adding the missing edge in red instead
gives a red path $1rs6$ of length three.

The edges $12,23,34,45,56$ are green. The possible ordered
pairs $(r,s)$ are
\[
 (3,7),(4,2),(4,7),(5,2),(5,3),(5,7),(7,2),(7,3),(7,4).
\]
Reversing the green path sends $i$ to $7-i$ for $i\leq6$
and fixes $7$. Up to this reversal, the five cases are
\[
 \mathrm{A}:(3,7),\quad \mathrm{B}:(4,2),\quad
 \mathrm{C}:(4,7),\quad \mathrm{D}:(5,2),\quad
 \mathrm{E}:(5,7).
\]

Table~\ref{tab:k7-hand} completes these cases by elementary
forcing. Its notation is as follows. $R_{ij}$ and $G_{ij}$
specify the colour of an edge. $R_{i_1\cdots i_4}$ and
$G_{i_1\cdots i_6}$ specify cycles, closed back to their first
vertices. An entry $G_{ij}[R_{abcd}]$ means that all other
edges of the indicated four-cycle are already red, so $ij$
must be green; $R_{ij}[G_{abcdef}]$ has the analogous meaning.
Read each row from left to right, and the successive lines in
its third column from top to bottom. The last column is a
monochromatic forbidden cycle.

Each row starts afresh with the green path, the red path for
its lettered case, and the extra assumptions in its second
column. The rows cover both colours of $17$ in cases A and D,
both colours of $15$ in case C, and the indicated further
binary choices in B and E. Every colouring is covered.
Every listed inference uses one explicitly displayed cycle.
\end{proof}

\begingroup\footnotesize
\setlength{\tabcolsep}{3pt}
\begin{longtable}{@{}l p{22mm} l l@{}}
\caption{The twelve branches in the hand proof of
$K_7-e\arr(C_4,C_6)$. Bracketed cycles justify individual
forced edges.}\label{tab:k7-hand}\\
\toprule Case & Assumptions & Forced edges and supporting cycles & Contradiction\\
\midrule\endfirsthead
\multicolumn{4}{c}{\small\textbf{Table \thetable.} Continued}\\[3pt]
\toprule Case & Assumptions & Forced edges and supporting cycles & Contradiction\\
\midrule\endhead
\bottomrule\endfoot
A1 & $R_{17}$ & \begin{tabular}[t]{@{}l@{}}$G_{36}\,[\!R_{1367}\!],\quad R_{14}\,[\!G_{123654}\!]$\\
$G_{47}\,[\!R_{1374}\!],\quad G_{46}\,[\!R_{1467}\!]$\\
$R_{15}\,[\!G_{123465}\!],\quad R_{27}\,[\!G_{236547}\!]$\\
$G_{57}\,[\!R_{1375}\!],\quad G_{25}\,[\!R_{1527}\!]$\end{tabular} & $G_{236475}$\\[5pt]
A2 & $G_{17}$ & \begin{tabular}[t]{@{}l@{}}$R_{57}\,[\!G_{123457}\!],\quad G_{15}\,[\!R_{1375}\!]$\\
$R_{46}\,[\!G_{123465}\!],\quad R_{27}\,[\!G_{154327}\!]$\\
$G_{24}\,[\!R_{2467}\!],\quad R_{36}\,[\!G_{124365}\!]$\\
$G_{35}\,[\!R_{3576}\!],\quad G_{47}\,[\!R_{3647}\!]$\end{tabular} & $G_{123547}$\\[5pt]
B1 & $R_{17}$ & \begin{tabular}[t]{@{}l@{}}$G_{27}\,[\!R_{1427}\!],\quad R_{67}\,[\!G_{234567}\!]$\\
$G_{46}\,[\!R_{1467}\!],\quad G_{47}\,[\!R_{2476}\!]$\\
$R_{57}\,[\!G_{234657}\!],\quad R_{35}\,[\!G_{235647}\!]$\\
$R_{36}\,[\!G_{236547}\!]$\end{tabular} & $R_{3576}$\\[5pt]
B2 & $G_{17},\ R_{15}$ & \begin{tabular}[t]{@{}l@{}}$R_{57}\,[\!G_{123457}\!],\quad G_{25}\,[\!R_{1425}\!]$\\
$G_{47}\,[\!R_{1475}\!],\quad R_{37}\,[\!G_{125437}\!]$\\
$R_{13}\,[\!G_{132547}\!]$\end{tabular} & $R_{1375}$\\[5pt]
B3 & $G_{17},\ G_{15}$ & \begin{tabular}[t]{@{}l@{}}$R_{46}\,[\!G_{123465}\!],\quad R_{27}\,[\!G_{154327}\!]$\\
$G_{67}\,[\!R_{2467}\!],\quad R_{13}\,[\!G_{134567}\!]$\\
$R_{36}\,[\!G_{154367}\!]$\end{tabular} & $R_{1364}$\\[5pt]
C1 & $R_{15}$ & \begin{tabular}[t]{@{}l@{}}$G_{57}\,[\!R_{1475}\!],\quad R_{17}\,[\!G_{123457}\!]$\\
$G_{46}\,[\!R_{1467}\!],\quad R_{27}\,[\!G_{234657}\!]$\\
$G_{24}\,[\!R_{1427}\!],\quad G_{25}\,[\!R_{1527}\!]$\\
$R_{13}\,[\!G_{125643}\!],\quad R_{37}\,[\!G_{237564}\!]$\end{tabular} & $R_{1374}$\\[5pt]
C2 & $G_{15}$ & \begin{tabular}[t]{@{}l@{}}$R_{46}\,[\!G_{123465}\!],\quad G_{17}\,[\!R_{1467}\!]$\\
$R_{27}\,[\!G_{154327}\!],\quad G_{24}\,[\!R_{2467}\!]$\\
$G_{26}\,[\!R_{2647}\!],\quad R_{36}\,[\!G_{124365}\!]$\\
$R_{13}\,[\!G_{126543}\!]$\end{tabular} & $R_{1364}$\\[5pt]
D1 & $R_{17}$ & \begin{tabular}[t]{@{}l@{}}$G_{27}\,[\!R_{1527}\!],\quad R_{67}\,[\!G_{234567}\!]$\\
$G_{57}\,[\!R_{2576}\!],\quad R_{13}\,[\!G_{127543}\!]$\\
$R_{46}\,[\!G_{234657}\!],\quad G_{36}\,[\!R_{1367}\!]$\\
$G_{14}\,[\!R_{1467}\!]$\end{tabular} & $G_{123654}$\\[5pt]
D2 & $G_{17}$ & \begin{tabular}[t]{@{}l@{}}$R_{57}\,[\!G_{123457}\!],\quad G_{67}\,[\!R_{2576}\!]$\\
$R_{35}\,[\!G_{123567}\!],\quad R_{24}\,[\!G_{124567}\!]$\\
$G_{14}\,[\!R_{1425}\!],\quad G_{36}\,[\!R_{2536}\!]$\end{tabular} & $G_{123654}$\\[5pt]
E1 & $R_{47}$ & \begin{tabular}[t]{@{}l@{}}$G_{14}\,[\!R_{1475}\!],\quad R_{36}\,[\!G_{123654}\!]$\\
$G_{35}\,[\!R_{3576}\!],\quad R_{46}\,[\!G_{123564}\!]$\\
$R_{26}\,[\!G_{126534}\!],\quad G_{27}\,[\!R_{2647}\!]$\\
$G_{37}\,[\!R_{3647}\!]$\end{tabular} & $G_{127354}$\\[5pt]
E2 & $G_{47},\ R_{13}$ & \begin{tabular}[t]{@{}l@{}}$G_{37}\,[\!R_{1375}\!],\quad R_{26}\,[\!G_{237456}\!]$\\
$G_{25}\,[\!R_{2576}\!],\quad R_{17}\,[\!G_{125437}\!]$\\
$R_{46}\,[\!G_{237465}\!],\quad G_{36}\,[\!R_{1367}\!]$\\
$G_{14}\,[\!R_{1467}\!]$\end{tabular} & $G_{123654}$\\[5pt]
E3 & $G_{47},\ G_{13}$ & \begin{tabular}[t]{@{}l@{}}$R_{26}\,[\!G_{126543}\!],\quad G_{25}\,[\!R_{2576}\!]$\\
$R_{37}\,[\!G_{125473}\!],\quad R_{46}\,[\!G_{125643}\!]$\\
$R_{17}\,[\!G_{132547}\!],\quad G_{14}\,[\!R_{1467}\!]$\\
$G_{35}\,[\!R_{1537}\!],\quad R_{36}\,[\!G_{123654}\!]$\\
$R_{27}\,[\!G_{127453}\!]$\end{tabular} & $R_{2637}$\\[5pt]
\end{longtable}
\endgroup

\section{A construction with missing cycle lengths}\label{sec:diamonds}
Put $W_5=K_1\vee C_4$ and $\mathcal H=\{C_6,K_4,W_5\}$.
For $r\ge3$, let $L_r$ have junction vertices $u_0,\ldots,u_r$
and two private vertices $a_i,b_i$ for $1\le i\le r$.
For each $i$, put all edges of a $K_4$ on
$\{u_{i-1},a_i,b_i,u_i\}$ except $u_{i-1}u_i$.
Finally add $u_0u_r$.

\begin{sproposition}\label{prop:diamonds52}
For $r\ge3$, the graph $L_r$ has order $3r+1$, size $5r+1$,
minimum degree three, and contains neither $K_4$ nor $W_5$.
Its set of cycle lengths is exactly
\[
 \{3,4\}\ \cup\ \{2r+1,2r+2,\ldots,3r+1\}.
\]
In particular $L_3$ is a ten-vertex, sixteen-edge
$\mathcal H$-free graph of minimum degree three.
\end{sproposition}
\begin{proof}
The counts and degrees follow from the construction. Remove the
edge $u_0u_r$. What remains is a chain of diamonds, whose blocks
are those diamonds. A cycle avoiding the removed edge is inside
one diamond and has length three or four. A cycle using it must
traverse the whole chain. Inside each diamond its terminal path
has length two or three, independently; this gives precisely
all lengths from $2r+1$ to $3r+1$ after restoring the edge.

Every triangle is contained in one diamond, and each outside
vertex has at most one neighbour in that diamond. No $K_4$
can occur. Every four-cycle is also in one diamond, which has
only four vertices; no outside vertex is adjacent to its four
vertices. No $W_5$ occurs.
\end{proof}

\section{Where computation enters the proof}\label{sec:cases}

The proof uses two arrow relations in Lemma~\ref{lem:three-inputs},
three neighbourhoods in Lemma~\ref{lem:ten-completion41} and four
octagon cases in Lemma~\ref{lem:blue-finite53}. Table~\ref{tab:cases}
gives the size of each formula and its certificate. The case identifiers
match those in the reproduction archive.

\begin{table}[ht]
\centering\small
\caption{The nine inputs and their archived certificates.
Variables include auxiliary variables. The last numerical column counts
clause additions in the archived RUP trace, not search nodes.}
\label{tab:cases}
\begin{tabular}{@{}lrrrp{46mm}@{}}
\toprule
Identifier & Variables & Clauses & Additions & Result and case\\
\midrule
\id{48T1}       &31&5\,135&17\,208&Lemma~\ref{lem:three-inputs}, $T_1\arr(C_4,C_8)$\\
\id{48T2}       &31&4\,567&16\,162&Lemma~\ref{lem:three-inputs}, $T_2\arr(C_4,C_8)$\\
\id{H10-I3}     &521&17\,903&6\,429&Lemma~\ref{lem:ten-completion41} ($I_3$)\\
\id{H10-K2\_K1}&521&17\,903&5\,340&Lemma~\ref{lem:ten-completion41} ($K_2\cup K_1$)\\
\id{H10-P3}     &521&17\,903&6\,224&Lemma~\ref{lem:ten-completion41} ($P_3$)\\
\id{B-root-1}   &1\,672&453\,834&61\,404&Lemma~\ref{lem:blue-finite53} (degree 1)\\
\id{B-root-2}   &1\,553&462\,022&55\,130&Lemma~\ref{lem:blue-finite53} (degree 2)\\
\id{B-leafK4}   &1\,335&35\,107&725&Lemma~\ref{lem:blue-finite53} (leaf $K_4$)\\
\id{B-C9}       &1\,085&362\,228&1\,446&Lemma~\ref{lem:blue-finite53} ($C_9$)\\
\midrule
Total &&1\,376\,602&170\,068&\\
\bottomrule
\end{tabular}
\end{table}

All forbidden subgraphs are ordinary subgraphs. Extra edges on
the vertices of a forbidden cycle do not affect the exclusion.

\subsection{The two arrow relations}\label{sec:twoarrows}

An arrow relation $T\to(C_4,C_8)$ means that every red--blue colouring
of $E(T)$ has a red $C_4$ or a blue $C_8$. Take ordered parts
$X=(x_1,\ldots)$, $Y=(y_1,\ldots)$ and $Z=(z_1,\ldots)$, and set
\[
 T_1=K_{4,3,3}-\{x_2y_2,y_3z_1\},\qquad
 T_2=K_{4,4,2}-x_1y_4.
\]
Both hosts have ten vertices and 31 edges. Lemma~\ref{lem:three-inputs} states their two arrow relations.
Each host edge has one variable, true for red and false for blue.
For every host $C_4$ the formula contains a negative clause on its
four edges; for every host $C_8$ it contains a positive clause on its
eight edges. The numbers of clauses of these two kinds are
$(131,5004)$ for $T_1$ and $(139,4428)$ for $T_2$.
There are no auxiliary variables or symmetry restrictions.
Consequently satisfiability is exactly the existence of an avoiding
colouring. The two certificates prove the arrow relations.

\subsection{The ten-vertex degree lemma}\label{sec:tenproof}

Write $W_5=K_1\vee C_4$ and
$\mathcal H=\{C_6,K_4,W_5\}$. Lemma~\ref{lem:ten-completion41} states that an $\mathcal H$-free graph on ten
vertices with at least 17 edges has a vertex of degree at most two.
Lemma~\ref{lem:ten-degree34} shows that a counterexample has a vertex
of degree exactly three. Label it 0 and label its neighbours
$1,2,3$. Their induced graph is triangle-free, since a triangle
together with 0 would be a $K_4$. Up to relabelling, their graph is
$I_3$, $K_2\cup K_1$, or $P_3$. These are exactly the three \id{H10}
inputs.

Each formula asserts no $C_6$, no $K_4$, no $W_5$, minimum degree
at least three, at least 17 edges, and the specified degree-three
root and neighbourhood. The clause counts are respectively
$12600$, $210$, $3780$, $360$, $941$, and $12$.
The last 12 clauses are units fixing the root's nine incident
edges and the three pairs in its neighbourhood. These clauses are
retained without simplification. There are 45 edge variables and
476 counter variables.
The three certificates prove Lemma~\ref{lem:ten-completion41}.
The deductions
\[
 \ex(q,\mathcal H)=2q-3\quad(2\le q\le11),
 \qquad \ex(12,\mathcal H)\le22
\]
in Theorem~\ref{thm:family42} also use the
hand proofs for smaller orders, degree deletion, and constructions
for the lower bounds. 

\subsection{The four octagon cases}\label{sec:octcases}

For all four blue inputs, $F$ has twelve vertices and satisfies
\begin{equation}\label{eq:blue}
 e(F)\ge23,\quad C_8\nsubseteq F,\quad
 K_{4,5}\nsubseteq\overline F,\quad
 e(F[S])\ge2\ \text{for every }|S|=7.
\end{equation}
Lemma~\ref{lem:blue-finite53} rules out each of the following four cases.
\begin{enumerate}
\item $\delta(F)=1$, with a chosen minimum-degree root such that
adding any missing edge incident with that root creates a $C_8$.
\item The same statement with $\delta(F)=2$.
\item $\delta(F)\ge3$, and a clique on vertices $0,1,2,3$ whose
vertices $1,2,3$ have no neighbours outside that clique. This is
the leaf $K_4$ case.
\item $\delta(F)\ge3$, and a cycle on vertices $0,1,\ldots,8,0$.
\end{enumerate}
The first two inputs use root 11 with neighbourhood
$P=\{0,\ldots,d-1\}$, where $d=1$ or $2$, and put $H=F-11$.
They require $e(H)\ge23-d$. For every $w\in V(H)\setminus P$,
auxiliary variables specify a simple six-edge path in $H$ from
some member of $P$ to $w$. Such a path is exactly what remains
from an octagon created by adding $11w$, after removing its two
edges incident with 11. Only saturation at the root is imposed;
full saturation is not an additional encoded assumption.
All octagons in $H$ are forbidden. When $d=2$, every six-edge
path from 0 to 1 in $H$ is also forbidden, since it would complete
an octagon through 11.

In the leaf case, the clique edges and the 24 excluded external
edges give 30 fixed units. In the nine-cycle case, the nine cycle
edges are present and its nine distance-two chords are absent.
Each such chord would otherwise form an octagon with the other
seven-edge arc. These are 18 fixed units. Neither high-degree
input assumes that the graph has exactly 23 edges.

Here the coverage argument is mathematical. Under
\eqref{eq:blue}, edges can be added until the graph is
$C_8$-saturated. The other three conditions in \eqref{eq:blue}
are preserved. A saturated graph is connected: an edge joining
different components would create no cycle. Its minimum
degree is positive. Minimum degree one or two gives the first
two cases. For minimum degree at least three, the hand block
argument yields a leaf $K_4$ or a 2-connected graph; the hand
cycle argument in the latter case yields a $C_9$. This gives the
last two cases. The reduction does not invoke the desired blue
edge bound.

Theorem~\ref{thm:blue-witness53} shows that every
twelve-vertex $C_8$-free graph
with at least 23 edges has a four-set with at most three external
neighbours or a seven-set spanning at most one edge. The first
alternative is equivalent to a $K_{4,5}$ in the complement.
The hand proofs of $K_{4,5}\arr(C_4,C_6)$ and
$K_7-e\arr(C_4,C_6)$ in Section~\ref{sec:hand-arrows} then give
the blue edge bound in Corollary~\ref{cor:blue-colour53}.

\section{Reconstructing the input formulas}\label{sec:reconstruct}

A C++14 program constructs each formula directly from the graph
definitions. It numbers the edge variables of a complete graph by
\[
 \operatorname{var}(ab)=\frac{a(2n-a-1)}2+b-a
 \qquad(0\le a<b<n).
\]
The arrow inputs instead number their 31 host edges in increasing
endpoint order. In the low-degree blue inputs, the 55 edges of
$H$ retain their twelve-vertex variable numbers. Cycle enumeration
fixes the least vertex first and requires the second vertex to be
smaller than the last, eliminating exactly rotations and reversals.

For a forbidden subgraph, one negative clause forbids all its
edges being present. The complement condition in \eqref{eq:blue}
uses a positive clause on the 20 cross-edges of every disjoint
four-set and five-set. The seven-set condition uses, for each
seven-set, the 21 positive clauses obtained by omitting one of
its 21 possible edges. Degree at least $d$ is expressed by a
positive clause on all incident edges outside each possible
$(d-1)$-subset.

The edge lower bounds use an explicit counter, with no external
cardinality library. For counted variables $x_1,\ldots,x_m$ and
lower bound $L$, put $k=m-L$. States $s_{i,j}$, with
$1\le j\le k$ and $j\le i\le j+L-1$, mean that at least $j$
of the first $i$ edges are absent. The four clause families are
\begin{align*}
 x_i\lor s_{i,1}
 &\quad(1\le i\le L),\\
 \neg s_{i,j}\lor s_{i+1,j}
 &\quad(1\le j\le k,\ j\le i\le j+L-2),\\
 x_i\lor\neg s_{i-1,j-1}\lor s_{i,j}
 &\quad(2\le j\le k,\ j\le i\le j+L-1),\\
 x_i\lor\neg s_{i-1,k}
 &\quad(k+1\le i\le m).
\end{align*}
An assignment with at most $k$ absent edges extends by giving
the states their stated meanings. If instead the first
$k+1$ absent edges occur at $t_1<\cdots<t_{k+1}$, the first
three families successively force the corresponding states,
and the last family contradicts absence of edge $t_{k+1}$.
The counter is equivalent, after existentially quantifying
its states, to the required lower bound. Its parameters $(m,L)$
are $(45,17)$, $(55,22)$, $(55,21)$ and $(66,23)$ for the
hexagon, degree-one, degree-two and high-degree blue cases.

The path variables in the low-degree inputs select one vertex
at each of seven positions, disallow repetitions, and require
an edge between consecutive selected vertices. The first
position belongs to $P$ and the last is the prescribed $w$.
This encodes an actual simple path, rather than a walk or a
reachability approximation.

All four blue inputs also compare neighbourhood rows
lexicographically within permitted vertex classes. These
restrictions preserve a representative of every graph under
consideration. Choose a labelling whose upper-triangle
adjacency string is lexicographically largest among the
permitted permutations. Swapping two vertices within one class
shows that their rows, read in the same column order with those
two columns omitted, have the required lexicographic order.
Prefix variables encode these comparisons. The low-degree
classes are $P$ and $V(H)\setminus P$; the high-degree classes
are $\{4,\ldots,11\}$ in the leaf case and
$\{9,10,11\}$ in the cycle case. These ordering rules can leave several labellings of the same graph.

The encoding notes in the archive specify the index of each auxiliary
variable and every prefix clause. The input audit compares these
indices and the entire clause multiset, including repeated clauses.
Fixed-unit
simplification is applied only at the documented stages.
There are two deliberate deduplication stages: the combined
positive graph clauses in the low-degree blue cases and the
simplified octagon clauses in the high-degree cases. Other
multiplicities are retained. Literal order within a clause and
the order of clauses may differ in a regenerated file; neither
affects its Boolean meaning or the multiset comparison.

\section{What a certificate proves}\label{sec:rup}

SAT search attempts to find a satisfying assignment or to derive
a contradiction. A separate C++14 checker verifies the trace by
reverse unit propagation (RUP). For each added clause $C$, the checker
temporarily falsifies its literals and performs unit propagation
in the accumulated clause database. A conflict proves that the
database implies $C$. Inductively, every accepted addition is
a consequence of the original input. Acceptance requires a
final explicit empty-clause addition, which proves that input
unsatisfiable.

Deletion records are parsed but ignored. Retaining previously
proved clauses is sound because they are still consequences of
the original input. The checker validates syntax, variable
bounds and the complete trace, including material following an
empty addition. It uses dynamically allocated watched-literal
storage and does not use a fixed small-variable bit mask.
Its source is included in the reproduction archive.

The case reductions and the graph interpretations of the clauses
are proved in Sections~\ref{sec:cases} and~\ref{sec:reconstruct}.
The two computational steps are the reconstruction of the input
and the verification of the certificate for that input.
Algorithm~\ref{alg:replay} describes both steps.

\begin{rblock}{alg:replay}{Verify the nine archived certificates}
\pline{0}{\textbf{for} each case in Table~\ref{tab:cases} \textbf{do}}
\pline{1.3}{Construct the formula from the graph conditions and the variable numbering rules.}
\pline{1.3}{Compare its clause multiset with the archived input. Reject on any difference.}
\pline{1.3}{Initialise the clause database $D$ with the archived input and set $b\gets 0$.}
\pline{1.3}{\textbf{for} each record of the archived trace in order \textbf{do}}
\pline{2.6}{Validate the syntax and variable indices. Reject any invalid record.}
\pline{2.6}{\textbf{if} the record is a deletion \textbf{then continue}.}
\pline{2.6}{Let $C$ be the added clause. Temporarily set all its literals to false.}
\pline{2.6}{Run unit propagation in $D$. Reject unless a conflict occurs.}
\pline{2.6}{Undo the temporary assignments and add $C$ to $D$.}
\pline{2.6}{\textbf{if} $C$ is empty \textbf{then} set $b\gets 1$.}
\pline{1.3}{Reject unless $b=1$ and the final addition is the empty clause.}
\pline{0}{Accept all nine certificates.}
\end{rblock}

The two hand proofs are in Section~\ref{sec:hand-arrows}.
The colouring in Theorem~\ref{thm:lower} proves the lower bound.
The values $\ex(11,C_4)=18$ and $\ex(12,C_4)=21$ come from the
tables of Afzaly and McKay~\cite{McKay}. The main text uses them in the edge counts for the red graph.

\section{Reproduction and recorded runs}\label{sec:runs}

Version~2 includes a bilingual guide, C++14 source code, build instructions,
Windows x64 executables, and the inputs and traces. The executables
run without Python, Visual Studio or a separate SAT solver.
The Windows build uses the Visual Studio C++ tools and a static runtime.

\begin{rblock}{alg:reproduce}{Reproduce the computations and check the new proofs}
\pline{0}{Check the distributed files against the SHA-256 manifest.}
\pline{0}{Verify all archived certificates by Algorithm~\ref{alg:replay}.}
\pline{0}{\textbf{for} each of the nine cases in Table~\ref{tab:cases} \textbf{do}}
\pline{1.3}{Regenerate the formula $F$ and compare its clause multiset with the archived one.}
\pline{1.3}{Run the solver on $F$ with proof logging enabled. Require exit status $20$.}
\pline{1.3}{Check the new trace against this same $F$ by the proof test in Algorithm~\ref{alg:replay}.}
\pline{1.3}{Require checker exit status $0$.}
\pline{0}{Report success only if all steps succeed for every case.}
\end{rblock}

The proof producer uses
\href{https://github.com/audemard/glucose/releases/tag/4.2.1}{Glucose 4.2.1}
by Gilles Audemard and Laurent Simon, based on
\href{http://minisat.se/MiniSat.html}{MiniSat 2.2}.
The archive includes the source, hashes, licence, Windows adaptations
and wrapper. The core solver runs without external preprocessing.
Textual proof logging starts before the first input clause is added
and covers conflicts during input. The wrapper reports UNSAT only
after the solver returns that result and the proof stream closes
successfully. The separate checker then verifies the trace.

Each run records its status, the input audit and the proof checks.
Reproduction also retains the regenerated formulas, proofs and solver
logs. The guide explains how to use locally built programs, how to run
the two verification procedures separately and how to check a single
proof after auditing all nine inputs.

The authors completed Algorithm~\ref{alg:reproduce} for all nine cases
before repackaging the archive. Version~2 retains the original inputs,
proofs, code and executables, and omits earlier logs.
The manifest checks the distributed files byte for byte.
Reordering clauses and literals may change the solver's search and
its proof trace. Each new proof is checked against its own input.


\addcontentsline{toc}{section}{References}

\begin{thebibliography}{99}
\small\setlength{\bibsep}{5pt}\raggedright
\providecommand{\url}[1]{\normalfont{#1}}
\providecommand{\urlprefix}{Available from: }

\bibitem{EFRS}
Erd\H{o}s~P, Faudree~RJ, Rousseau~CC, et~al. Generalized Ramsey theory for
  multiple colors. J Combin Theory Ser B. 1976;\hspace{0pt}20(3):250--264.

\bibitem{Luczak}
{\L uczak}~T. $R(C_n,C_n,C_n)\leq(4+o(1))n$. J Combin Theory Ser B.
  1999;\hspace{0pt}75(2):174--187.

\bibitem{KSS}
Kohayakawa~Y, Simonovits~M, Skokan~J. The 3-colored Ramsey number of odd
  cycles. Electron Notes Discrete Math. 2005;\hspace{0pt}19:397--402.

\bibitem{JenssenSkokan}
Jenssen~M, Skokan~J. Exact Ramsey numbers of odd cycles via nonlinear
  optimisation. Adv Math. 2021;\hspace{0pt}376:107444.

\bibitem{FigajLuczakEven}
Figaj~A, {\L uczak}~T. The Ramsey number for a triple of long even cycles. J
  Combin Theory Ser B. 2007;\hspace{0pt}97(4):584--596.

\bibitem{BenevidesSkokan}
Benevides~FS, Skokan~J. The 3-colored Ramsey number of even cycles. J Combin
  Theory Ser B. 2009;\hspace{0pt}99(4):690--708.

\bibitem{Radziszowski}
Radziszowski~SP. Small Ramsey numbers. Electron J Combin. 2026;\hspace{0pt}DS1.
  Dynamic Survey, revision 18, 24 April 2026;
  \urlprefix\url{https://www.cs.rit.edu/~spr/ElJC/ejcram18.pdf}.

\bibitem{YangRowlinson}
Yang~Y, Rowlinson~P. On graphs without 6-cycles and related Ramsey numbers.
  Util Math. 1993;\hspace{0pt}44:192--196.

\bibitem{SunYang}
Sun~Y, Yang~Y. Study of the three color Ramsey number $R_3(C_8)$. J Beijing
  Jiaotong Univ. 2011;\hspace{0pt}35(2):14--17. Chinese;
  \urlprefix\url{https://jdxb.bjtu.edu.cn/EN/Y2011/V35/I2/14}.

\bibitem{McKayZhang1992}
McKay~BD, Zhang~KM. The value of the Ramsey number {$R(3,8)$}. J Graph Theory.
  1992;\hspace{0pt}16(1):99--105.

\bibitem{McKayRadziszowski1995}
McKay~BD, Radziszowski~SP. {$R(4,5)=25$}. J Graph Theory.
  1995;\hspace{0pt}19(3):309--322.

\bibitem{SunYangLinZheng2007}
Sun~Y, Yang~Y, Lin~X, et~al. The value of the Ramsey number {$R_4(C_4)$}. Util
  Math. 2007;\hspace{0pt}73:33--44.

\bibitem{McKay}
Afzaly~N, McKay~BD. Extremal graphs and Turan numbers [Internet].
  Combinatorial Data. [cited 2026 Sep 23].
  \urlprefix\url{https://users.cecs.anu.edu.au/~bdm/data/extremal.html}.

\bibitem{ZhangSun}
Zhang~R, Sun~Y. The bipartite Ramsey numbers $b(C_{2m};K_{2,2})$. Electron J
  Combin. 2011;\hspace{0pt}18(1):P51.
  \urlprefix\url{https://www.combinatorics.org/ojs/index.php/eljc/article/download/v18i1p51/pdf/}.

\bibitem{Ore}
Ore~O. Diameters in graphs. J Combin Theory. 1968;\hspace{0pt}5:75--81.

\bibitem{Dirac}
Dirac~GA. Some theorems on abstract graphs. Proc Lond Math Soc (3).
  1952;\hspace{0pt}2(1):69--81.
  \url{https://doi.org/10.1112/plms/s3-2.1.69}.

\bibitem{BrandtFaudreeGoddard}
Brandt~S, Faudree~R, Goddard~W. Weakly pancyclic graphs. J Graph Theory.
  1998;\hspace{0pt}27:141--176.
  \urlprefix\url{https://people.computing.clemson.edu/~goddard/papers/weakpanFinal.pdf}.

\bibitem{ZhangBroersmaChen}
Zhang~Y, Broersma~H, Chen~Y. Narrowing down the gap on cycle-star Ramsey
  numbers. J Comb. 2016;\hspace{0pt}7(2--3):481--493.
  \urlprefix\url{https://ris.utwente.nl/ws/portalfiles/portal/266031800/Zhang2016narrowing.pdf}.

\end{thebibliography}
\end{document}